\PassOptionsToPackage{sort&compress}{natbib}
\documentclass[preprint,10pt,numbers]{elsarticle}
\usepackage[margin=1in]{geometry}

\usepackage{amsmath,amssymb,amsthm,mathtools}
\usepackage{booktabs,graphicx,array}
\usepackage{xcolor}
\usepackage{enumitem}
\setlist[itemize,1]{label=$\bullet$}
\usepackage[colorlinks=true,linkcolor=blue!50!black,citecolor=blue!50!black,urlcolor=blue!50!black]{hyperref}
\usepackage{placeins}

\numberwithin{equation}{section}
\newtheorem{theorem}{Theorem}[section]
\newtheorem{proposition}[theorem]{Proposition}
\newtheorem{lemma}[theorem]{Lemma}
\newtheorem{corollary}[theorem]{Corollary}
\theoremstyle{definition}
\newtheorem{remark}[theorem]{Remark}
\newtheorem{assumption}[theorem]{Assumption}
\newtheorem{example}[theorem]{Example}

\newcommand{\meas}{\operatorname{meas}}

\newcommand{\diam}{\operatorname{diam}}
\newcommand{\osc}{\operatorname{osc}}
\newcommand{\Lip}{\operatorname{Lip}}
\newcommand{\R}{\mathbb R}
\newcommand{\Th}{\mathcal T_h}
\newcommand{\dd}{\,\mathrm d}
\newcommand{\grad}{\nabla}
\newcommand{\pos}[1]{\left[#1\right]_+}
\newcommand{\bpos}[1]{\bigl[#1\bigr]_+}
\newcommand{\w}{\mathbf w}
\newcommand{\zb}{\bar z}
\newcommand{\bt}{\tilde\beta}
\newcommand{\Cl}{\mathcal C}
\newcommand{\Bset}{\mathcal B}
\newcommand{\Q}{\mathcal Q}
\hypersetup{pdfauthor={Gabor Maros},pdftitle={Sharp mesh and contrast conditions for discrete maximum principles with variable diffusion}}
\begin{document}
\begin{frontmatter}

\title{Sharp mesh and contrast conditions for discrete maximum principles with variable diffusion}
\author{G\'abor Maros\corref{cor1}}
\ead{maros.gabor@sze.hu}
\cortext[cor1]{Corresponding author.}
\address{Department of Mathematics and Physics, Sz\'echenyi Istv\'an University, Egyetem t\'er 1, 9026 Gy\H{o}r, Hungary}
\begin{abstract}
When does a finite element solution satisfy the discrete maximum principle (DMP) for every diffusion coefficient within given bounds? For first-order Galerkin elements we compute the largest value of each stiffness entry over the coefficient class. Nonpositive values for all offdiagonal entries guarantee the DMP and are necessary on mesh families that contain vertex stars. By freezing coefficients, the results apply to nonlinear problems. On simplices we obtain one inequality per edge and free endpoint for scalar or tensor diffusion with drift, reaction and Robin terms. For pure tensor diffusion in two dimensions it reads $\tan(\alpha_1/2)\tan(\alpha_2/2)\le\mu_0/\mu_1$, where $\alpha_1,\alpha_2$ are the angles opposite an interior edge and $\mu_0,\mu_1$ are the diffusion bounds. For bilinear elements, the entry of an edge is an average of triangle entries. For pure scalar diffusion on squares, with arbitrary variation inside the cells, all offdiagonal entries stay nonpositive up to the contrast $\mu_1/\mu_0=1+32/(3\pi)\approx4.395$ under exact integration and $2+\sqrt3$ under two-point Gauss quadrature. On larger meshes the DMP can survive positive entries, because a coefficient that makes one entry positive also strengthens a two-step path between the same nodes. For pure scalar diffusion with full Dirichlet boundary, this can guarantee contrasts above one on Delaunay triangulations where the edge inequality allows none. Under exact integration it gives the DMP up to contrast $4.69$ on square grids with at least three cells in each direction, and on the $3\times3$ grid the DMP can fail at $4.82$. We also treat prisms, straight interfaces and Lipschitz coefficients.
\end{abstract}
\end{frontmatter}

\section{Introduction}
A diffusion problem without sources has its largest solution value on the boundary. A finite element solution need not have this property. When the discrete maximum principle (DMP) fails, computed concentrations or temperatures can leave their physical range~\cite{BJK24,BJK25}. For a \emph{given} diffusion coefficient, mesh conditions that guarantee the DMP are well understood. Often, however, the coefficient is not known in advance. It may depend on the solution, a material interface may cut an element at an unknown position, or only bounds for its values may be available. We therefore ask:

\begin{quote}
\emph{Let $\mu_0\le b\le\mu_1$. For which meshes and which contrasts $\kappa=\mu_1/\mu_0$ does the DMP hold for every coefficient $b$ within these bounds?}
\end{quote}

The question is delicate already on squares. For bilinear elements the product $\grad\phi_i\cdot\grad\phi_j$ of two neighbouring basis functions changes sign inside every cell. A coefficient that is large where the product is positive and small where it is negative can produce a positive offdiagonal stiffness entry, although the entry is negative for constant diffusion. The worst such coefficient is shown in Figure~\ref{fig:cut-comparison}(a).

For example, take a $2\times2$ grid of squares with centre $P$, and let $Q$ be the midpoint of the right side. In the two cells at the edge $PQ$, let $b=5$ in the half-disc of Figure~\ref{fig:cut-comparison}(a) and $b=1$ elsewhere. Prescribe the value $-1$ at $Q$ and $0$ at the other boundary nodes, without a source. The exact solution is nonpositive, but the finite element solution has the value $u_h(P)\approx+0.015$. This cannot happen for contrasts up to $1+32/(3\pi)\approx4.395$.

\paragraph{Approach} For a fixed pair of nodes, the stiffness entry is a linear function of the coefficient. If the values of the coefficient at different points can be chosen independently, the largest entry over a class of coefficients is obtained by maximizing the integrand at each point. We call this value the \emph{envelope} of the entry. If all envelopes are nonpositive, every matrix in the class is an M-matrix and the DMP follows. The converse holds on a \emph{star}, which consists of the cells around one vertex, with this vertex as the only free node. There a positive envelope immediately gives a coefficient and boundary data that violate the DMP. The sign condition on the envelopes is thus sharp for every family of meshes that contains the relevant stars.

We use the word \emph{sharp} in this sense. The \emph{entry threshold} is the largest contrast at which all offdiagonal entries are nonpositive for every coefficient in the class. On families containing stars it is also the largest contrast that guarantees the DMP. On a fixed larger mesh the DMP may survive some positive entries~\cite{RS82,KKN01,DDS05,DS25}. We show that this happens systematically, because a coefficient that makes one entry positive also strengthens a two-step path between the same nodes. The resulting path criterion gives larger guaranteed contrasts under additional assumptions on the mesh.

\paragraph{Main results} Table~\ref{tab:summary} lists the conditions. The main points are the following.
\begin{itemize}[leftmargin=*]
\item \emph{Simplices} (Section~\ref{sec:simplex}). One inequality per edge and free endpoint guarantees the DMP for scalar or tensor diffusion with drift, reaction and Robin terms, including the case of equality. On families containing stars it is also necessary. For pure diffusion in two dimensions it becomes a contrast-dependent Delaunay condition on the two angles opposite an edge. On larger triangulations the path criterion extends the guarantee. On three Delaunay meshes it raises the guaranteed contrast for scalar diffusion from about $1.01$ to between $1.39$ and $2.52$.
\item \emph{Rectangles and squares} (Section~\ref{sec:rect}). The bilinear entry of an edge is an average of triangle entries, so that rectangles and triangles satisfy the same criterion. On squares with arbitrary scalar variation inside the cells, the entry threshold is $1+32/(3\pi)\approx4.395$ under exact integration. It depends on the quadrature rule, and not monotonically.
\item \emph{Larger square meshes} (Subsection~\ref{sec:fixed}). For pure scalar diffusion with full Dirichlet boundary and exact integration, the DMP holds up to contrast $4.69$ on all square meshes on which every free vertex has a free horizontal and a free vertical neighbour, uniformly under refinement. On the $3\times3$ grid it can fail at contrast $4.82$. On grids that are two cells wide the entry threshold is sharp.
\item \emph{Prisms} (Section~\ref{sec:prism}). There is an optimal ratio of height to base length. On lattice meshes the assembled contributions of neighbouring prisms allow a larger contrast than the local optimum, if the latter exists and the base is not equilateral.
\item \emph{Structured coefficients} (Section~\ref{sec:beyond}). If each cell contains at most one straight interface, the threshold on squares rises to $1+3\sqrt6/2\approx4.674$. For Lipschitz coefficients the global contrast becomes irrelevant on fine meshes.
\end{itemize}
Freezing the coefficients at a discrete solution extends the sufficient conditions to nonlinear problems. In Section~\ref{sec:beyond} the frozen coefficient itself must have the required structure on each cell.

\begin{table}[!htbp]\centering\small
\caption{Main results for diffusion between $\mu_0$ and $\mu_1$ with contrast $\kappa=\mu_1/\mu_0$, reaction at most $\beta$ and mesh size $h$. Integration is exact unless indicated. Except in the first row, conditions without $\beta$ are for pure diffusion. The third column shows what is restricted besides the contrast. The conditions are sharp on families containing the relevant stars (for rectangles, the star of four congruent cells), except for the two rows on larger meshes and the simplified condition in the last row.}\label{tab:summary}\par\smallskip
\setlength{\tabcolsep}{4pt}
\renewcommand{\arraystretch}{1.12}
\begin{tabular*}{\linewidth}{@{\extracolsep{\fill}}>{\raggedright\arraybackslash}p{.27\linewidth}>{\raggedright\arraybackslash}p{.43\linewidth}>{\raggedright\arraybackslash}p{.12\linewidth}>{\raggedright\arraybackslash}p{.12\linewidth}@{}}
\toprule
\textbf{Setting} & \textbf{Condition or threshold} & \textbf{Restricts} & \textbf{Reference}\\
\midrule
Simplices, any dimension, drift, reaction, Robin terms & $\mathcal E_{PQ}\le0$ for each free $P$ and each neighbour $Q$ & angles, size & Thm.~\ref{thm:edge}\\
Triangles, tensor diffusion & $\tan(\alpha_1/2)\tan(\alpha_2/2)\le1/\kappa$, on a Neumann edge $\alpha\le2\arctan(\kappa^{-1/2})$ & angles & Cor.~\ref{cor:edge2d}\\
Triangles, scalar diffusion & $g_\kappa(\alpha_1)+g_\kappa(\alpha_2)\ge0$ with the weighted cotangent \eqref{eq:cotcrit}, on a Neumann edge $\alpha\le\pi/2$ & angles & Cor.~\ref{cor:edge2d}\\
Larger Delaunay triangulations, scalar diffusion, full Dirichlet boundary & edge criterion or path condition \eqref{eq:tripath} & angles & Thm.~\ref{thm:tripath}\\
\midrule
Rectangles with sides $H_1\ge H_2$, $\rho=H_1/H_2$ & $\rho^2+\frac{3\pi}{32}(\kappa-1)\rho^3+\frac{\beta H_1^2}{3\mu_0}\le2$ & shape, size & Thm.~\ref{rectangle}\\
Squares & $\kappa\le1+32/(3\pi)\approx4.395$ & -- & Thm.~\ref{rectangle}\\
Squares, $2\times2$ Gauss rule & $\kappa\le2+\sqrt3\approx3.732$ & -- & Cor.~\ref{gauss2}\\
Larger square meshes, full Dirichlet boundary & if every free vertex has a free horizontal and a free vertical neighbour, the largest contrast that is safe on all such meshes lies in $[4.69,4.82)$, for the $2\times2$ Gauss rule in $[4.04,4.19)$ & -- & Thm.~\ref{thm:fixed}, Prop.~\ref{prop:upper}\\
\midrule
Prisms, equilateral base & $H/h\approx0.725$ is optimal and gives $\kappa\approx2.009$ & shape & Cor.~\ref{opt}\\
Layered lattice prisms & assembled optimum exceeds the local one, if that exists and the base is not equilateral & shape & Cor.~\ref{cor:lattice}\\
\midrule
Squares, one straight interface per cell & $\kappa\le1+3\sqrt6/2\approx4.674$ & -- & Prop.~\ref{prop:straight}\\
Squares, Lipschitz constant $L$ & $S_{Lh}+\beta h^2/18\le0$. It suffices that $\frac{3Lh}{20}+\frac{\beta h^2}3\le\mu_0$. & size & Thm.~\ref{lipsharp}, Prop.~\ref{prop:slope}\\
\bottomrule
\end{tabular*}
\end{table}

\paragraph{Relation to earlier work} Matrix criteria for the DMP go back to~\cite{Cia70,CR73}; see the surveys~\cite{Vej11,BJK24} and the monograph~\cite{BJK25}. The discrete Green function and the elliptic projection characterize the DMP for a fixed problem~\cite{Vej12}, and necessary and sufficient conditions are known in one dimension~\cite{Vej1D12}. On simplicial meshes, conditions for a prescribed diffusion tensor are given in~\cite{LH10,Hua11,LHQ14,MN15}, and assembled angle conditions for the Poisson equation on tetrahedra in~\cite{AAKS26}. For nonlinear problems see~\cite{KK05,KK06,KKK07,WZ12,KK15,Bah24,PZ20,PZ20b}. The general theorems of~\cite{KK05,KKK07} are formulated for simplicial elements or assume that $\grad\phi_i\cdot\grad\phi_j\le0$ at every point. Bilinear elements never satisfy this pointwise condition.

The closest results for rectangles and prisms are those of~\cite{CH84,HKV09,BKK25}; see also~\cite{FHK04,VKH10} for parabolic problems and~\cite{KV10} for a comparison of element shapes. Theorems~4.3 and~4.4 of~\cite{BKK25} give computable conditions for constant diffusion and bounded nonlinear reaction. We recover the rectangular condition at $\kappa=1$. Extending the separate directional estimates of~\cite{BKK25} to variable diffusion would give $\kappa\le2$ on squares, whereas maximizing the sum of the directional terms gives $\kappa\le4.395$.

Inverse positivity without the M-matrix property has been studied through matrix splittings~\cite{BH64,Lor77,Bou07} and used for higher-order schemes~\cite{LZ20,CZ24}. For triangles, Ruas Santos~\cite{RS82} showed that the DMP can hold in some cases although both angles opposite an edge are obtuse, see~\cite{KKN01}. For the Poisson equation on tetrahedra, Korotov, K\v{r}\'{i}\v{z}ek and Neittaanm\"aki~\cite{KKN01} showed that the DMP can tolerate slightly obtuse angles, because two-step paths compensate for the resulting positive entries. Dr\u{a}g\u{a}nescu and Scott~\cite{DS25} extend strong DMPs from macroelements to the whole domain. We use compensating paths for positive entries that are caused by the coefficient. Since neighbouring entries share the coefficient on a common cell, the resulting bounds hold for a whole class of coefficients. Other approaches change the discretization, for example by flux correction~\cite{KSS09,BJK24} or special quadrature~\cite{LZ25}. We keep the Galerkin method unchanged. We consider the strict DMP throughout and not weak forms with a constant as in~\cite{Sch80}.

\paragraph{Outline} Section~\ref{sec:model} introduces the discretization and the matrix criterion. Section~\ref{sec:matrix} develops the envelopes, the star argument and the path criterion. Sections~\ref{sec:simplex}--\ref{sec:prism} treat simplices, rectangles and prisms, and Section~\ref{sec:beyond} treats coefficients with additional spatial structure. Section~\ref{sec:numerics} contains numerical experiments, and Section~\ref{sec:conclusion} explains how to apply the criteria. Three technical proofs are given in the appendix. The supplement, provided as ancillary files, contains a supplementary note, all scripts and data, and exact certificates.

\section{Model problem and matrix criterion}\label{sec:model}
\subsection{The boundary value problem}
We consider
\begin{equation}\label{eq:model}
\left\{
\begin{aligned}
-\operatorname{div}\big(\mathbf B(x,u,\nabla u)\nabla u\big)+\w(x,u,\nabla u)\cdot\nabla u+r(x,u,\nabla u)\,u&=f(x) &&\text{in }\Omega,\\
\mathbf B(x,u,\nabla u)\nabla u\cdot\nu+z(x,u)\,u&=\gamma(x) &&\text{on }\Gamma_N,\\
u&=g(x) &&\text{on }\Gamma_D,
\end{aligned}\right.
\end{equation}
where $\Omega\subset\R^d$, $d\ge2$, is a bounded domain with outward unit normal $\nu$. The coefficients are the diffusion tensor $\mathbf B$, the drift $\w$, the reaction coefficient $r$ and the Robin coefficient $z$.

\begin{assumption}\label{ass:main}
\begin{enumerate}[label=(\alph*)]
\item $\Omega$ is a connected bounded Lipschitz polytope. The sets $\Gamma_N,\Gamma_D\subset\partial\Omega$ are disjoint and relatively open, $\overline{\Gamma_N}\cup\overline{\Gamma_D}=\partial\Omega$ and $\meas_{d-1}(\Gamma_D)>0$.
\item $\mathbf B$, $\w$, $r$ and $z$ are measurable in $x$ and continuous in the other arguments, $f\in L^2(\Omega)$, $\gamma\in L^2(\Gamma_N)$, and the Dirichlet data are given as a continuous finite element trace.
\item $\mathbf B(x,\xi,\eta)$ is symmetric, and there are constants $0<\mu_0\le\mu_1$ and $\beta,\omega,\zb\ge0$ such that for all arguments and all $\zeta\in\R^d$
\begin{equation}\label{eq:bounds}
\mu_0|\zeta|^2\le\mathbf B(x,\xi,\eta)\zeta\cdot\zeta\le\mu_1|\zeta|^2,\quad 0\le r(x,\xi,\eta)\le\beta,\quad |\w(x,\xi,\eta)|\le\omega,\quad 0\le z(x,\xi)\le\zb .
\end{equation}
\end{enumerate}
\end{assumption}

We call $\kappa:=\mu_1/\mu_0\ge1$ the \emph{contrast}. The scalar interior model of~\cite{BKK25} is the case $\mathbf B=b\,\mathbf I$, $\w=0$, $z=0$. For pure Dirichlet data and $f\le0$, the weak maximum principle~\cite[Theorem~8.1]{GT01} bounds the exact solution by $\max(0,\sup_{\partial\Omega}g)$. We study the discrete analogue of this bound.

\subsection{Finite element discretization}
The mesh consists of affine simplices, axis-parallel boxes or right triangular prisms. It is conforming, any two cells are connected by a chain of cells with common facets, and $\Gamma_D$ and $\Gamma_N$ are unions of mesh facets. Let $V_h$ be the corresponding first-order space (linear, multilinear or prismatic) with nodal basis $\phi_1,\dots,\phi_{n+m}$. The basis functions satisfy
\[
 0\le\phi_i\le1,\qquad \textstyle\sum_i\phi_i\equiv1,\qquad \phi_i(P_j)=\delta_{ij}.
\]
The nodes $P_1,\dots,P_n$ do not lie on $\overline{\Gamma_D}$ and are called \emph{free}. The nodes $P_{n+1},\dots,P_{n+m}$ on $\overline{\Gamma_D}$ are called \emph{Dirichlet nodes}. We put $V_h^0=\{v_h\in V_h:v_h=0\text{ on }\Gamma_D\}$.

To \emph{freeze} the coefficients at $v_h\in V_h$ means to replace $u$ and $\nabla u$ in their arguments by $v_h$ and $\nabla v_h$. The frozen coefficients depend only on $x$ and define a linear problem. A discrete solution is a function $u_h\in V_h$ with trace $g_h$ that solves the linear problem frozen at $u_h$ itself, that is,
\begin{equation}\label{eq:weak}
\int_\Omega\big(\mathbf B\nabla u_h\cdot\nabla v_h+(\w\cdot\nabla u_h)v_h+r\,u_hv_h\big)\dd x+\int_{\Gamma_N}z\,u_hv_h\dd\sigma=\int_\Omega fv_h\dd x+\int_{\Gamma_N}\gamma v_h\dd\sigma
\end{equation}
for all $v_h\in V_h^0$, with coefficients evaluated at $(x,u_h,\nabla u_h)$. A DMP that holds for \emph{all} frozen coefficients within the bounds \eqref{eq:bounds} therefore holds for every discrete solution of the nonlinear problem. This is why uniform statements over coefficient classes are useful.

Let $\mathbf c$ and $\mathbf c_\partial$ be the vectors of free and prescribed nodal values, and let $\mathbf F$ be the load vector. The frozen problem is the linear system
\begin{equation}\label{eq:system}
 \mathbf A\mathbf c+\tilde{\mathbf A}\mathbf c_\partial=\mathbf F,
\end{equation}
where the free rows $i\le n$ of $(\mathbf A\mid\tilde{\mathbf A})$ have the entries
\begin{equation}\label{eq:entries}
a_{ij}=\int_\Omega\Big(\mathbf B\nabla\phi_j\cdot\nabla\phi_i+(\w\cdot\nabla\phi_j)\phi_i+r\,\phi_i\phi_j\Big)\dd x+\int_{\Gamma_N}z\,\phi_i\phi_j\dd\sigma ,\qquad 1\le j\le n+m.
\end{equation}
For $\w=0$ the matrix $\mathbf A$ is symmetric positive definite. We use exact integration unless stated otherwise. Subsection~\ref{sec:quad} treats quadrature.

\subsection{The classical matrix criterion}
Since the basis functions sum to one, the full row sums are
\begin{equation}\label{eq:rowsum}
 \sum_{j=1}^{n+m}a_{ij}=\int_\Omega r\phi_i\dd x+\int_{\Gamma_N}z\phi_i\dd\sigma\ge0 .
\end{equation}
A \emph{strictly negative path} from a free node $i_0$ is a sequence $i_0,\dots,i_k$ with $i_0,\dots,i_{k-1}$ free, $i_k$ a Dirichlet node, and $a_{i_\ell i_{\ell+1}}<0$ for $0\le\ell<k$.

\begin{lemma}[Matrix criterion~\cite{Far10,BKK25,BP94,AF16}]\label{lem:matrix}
Let all offdiagonal entries in the free rows be nonpositive. Assume in addition that $\w=0$ or that every free node has a strictly negative path to a Dirichlet node. Then the frozen problem is uniquely solvable, and for $f\le0$ and $\gamma\le0$
\begin{equation}\label{eq:DMP}
 \max_{\overline\Omega}u_h\le\max\{0,\max_{\overline{\Gamma_D}}g_h\}.
\end{equation}
\end{lemma}
\begin{proof}
If $\w=0$, then $\mathbf A$ is symmetric positive definite with nonpositive offdiagonals and hence a nonsingular M-matrix~\cite{BP94}. In the second case, \eqref{eq:rowsum} shows that $\mathbf A$ is weakly diagonally dominant, with strict dominance in every row that has a negative entry in a Dirichlet column. The paths make it weakly chained diagonally dominant and thus again a nonsingular M-matrix~\cite{SC74,AF16}. Put $g^\ast=\max\{0,\max_{\overline{\Gamma_D}}g_h\}$. Since $\tilde{\mathbf A}\le0$, $\mathbf c_\partial\le g^\ast\mathbf1$ and $\mathbf A\mathbf1+\tilde{\mathbf A}\mathbf1\ge0$, we obtain
\[
 \mathbf A(\mathbf c-g^\ast\mathbf1)=\mathbf F-\tilde{\mathbf A}(\mathbf c_\partial-g^\ast\mathbf1)-g^\ast(\mathbf A\mathbf1+\tilde{\mathbf A}\mathbf1)\le0 .
\]
Hence $\mathbf c\le g^\ast\mathbf1$ because $\mathbf A^{-1}\ge0$. The bound extends to $\overline\Omega$ because the basis functions are nonnegative and sum to one.
\end{proof}
For pure diffusion the row sums vanish and the same argument gives $\max u_h\le\max g_h$. Reversing all signs gives the minimum principle.

\section{Envelopes and the uniform maximum principle}\label{sec:matrix}
This section contains the general method. We compute the largest value of each stiffness entry (Theorem~\ref{exact}), show that nonpositive envelopes imply the DMP (Theorem~\ref{thm:borderline}), and use stars to prove that this condition is sharp (Lemma~\ref{star}). Subsection~\ref{sec:paths} extends the method to larger meshes, where positive entries can be compensated by two-step paths.

\subsection{Coefficient classes and envelopes}\label{robust}
Let $\Bset$ be a nonempty compact convex set of symmetric matrices with $\mu_0 I\preceq B\preceq\mu_1 I$ for all $B\in\Bset$. The \emph{coefficient class} $\Cl=\Cl(\Bset,\omega,\beta,\zb)$ consists of all measurable fields with
\[
 \mathbf B(x)\in\Bset,\qquad |\w(x)|\le\omega,\qquad 0\le r(x)\le\beta\quad\text{a.e. in }\Omega,\qquad 0\le z(x)\le\zb\quad\text{a.e. on }\Gamma_N .
\]
Under Assumption~\ref{ass:main} with $\mathbf B(x,\xi,\eta)\in\Bset$, freezing at any $v_h$ gives a member of $\Cl$.

For $p,q\in\R^d$ let
\begin{equation}\label{support}
S_{\Bset}(p,q)=\max_{B\in\Bset}p^TBq
\end{equation}
be the largest diffusion integrand that the class allows for the gradients $p$ and $q$. For a cell $K$ and nodes $i\ne j$ of $K$ we define the \emph{envelope}
\begin{equation}\label{envelope}
E^K_{ij}=\int_K\left(S_{\Bset}(\grad\phi_i,\grad\phi_j)+\omega\phi_i|\grad\phi_j|+\beta\phi_i\phi_j\right)\dd x
+\zb\sum_{F\in\mathcal F_N(K)}\int_F\phi_i\phi_j\dd s ,
\end{equation}
where $\mathcal F_N(K)$ is the set of facets of $K$ on $\Gamma_N$. Each term is the pointwise maximum of the corresponding term in \eqref{eq:entries}. The next theorem states that nothing is lost by this pointwise maximization, even if the coefficients are required to be smooth. Let $a^K_{ij}$ be the contribution of $K$ to $a_{ij}$.

\begin{theorem}[Exact envelopes]\label{exact}
The supremum of $a^K_{ij}$ over $\Cl$ is $E^K_{ij}$, and it is attained. The supremum of the assembled entry $a_{ij}$ is $\sum_{K\supset\{i,j\}}E^K_{ij}$, and it is attained as well. Both suprema are the same over fields in $\Cl$ that are $C^\infty$ on $\overline\Omega$.
\end{theorem}
\begin{proof}
Pointwise maximization gives $a^K_{ij}\le E^K_{ij}$. For attainment, note that $(x,B)\mapsto\grad\phi_i(x)^TB\grad\phi_j(x)$ is measurable in $x$ and continuous in $B$. The measurable maximum theorem~\cite[Theorem 18.19]{AB06} gives a measurable field $\mathbf B_*(x)\in\Bset$ that attains $S_{\Bset}(\grad\phi_i,\grad\phi_j)$ almost everywhere. Together with $r=\beta$, $z=\zb$ and $\w=\omega\grad\phi_j/|\grad\phi_j|$ (zero where $\grad\phi_j=0$) it attains $E^K_{ij}$. The choices on different cells are independent, so all cells containing $i$ and $j$ attain their envelopes simultaneously.

The maximizing fields may jump. Extend them outside $\Omega$ by constant admissible values. Mollification with a nonnegative kernel of unit mass keeps the values in the closed convex sets $\Bset$ and $\{|\w|\le\omega\}$, and the mollified fields converge in $L^1(\Omega)$~\cite{Bre11}. Since $\phi_i$ and the elementwise gradients are bounded on the fixed mesh, the entries converge to the envelope.
\end{proof}
Each envelope concerns one pair of nodes. A field that maximizes one entry may decrease another, so a single field need not attain all envelopes at once. Subsection~\ref{sec:paths} exploits this.

For the two most common classes, $S_{\Bset}$ has a closed form. Put
\[
 \bar\mu=\tfrac12(\mu_0+\mu_1),\qquad \Delta_\mu=\tfrac12(\mu_1-\mu_0).
\]

\begin{proposition}[Scalar and full tensor classes]\label{structures}
For all $p,q\in\R^d$,
\begin{align}
\Bset=\{bI:\mu_0\le b\le\mu_1\}:\quad & S_{\Bset}(p,q)=\bar\mu\,p^Tq+\Delta_\mu|p^Tq|;\label{scalar}\\
\Bset=\{B:\mu_0I\preceq B\preceq\mu_1I\}:\quad & S_{\Bset}(p,q)=\bar\mu\,p^Tq+\Delta_\mu|p||q|.\label{tensor}
\end{align}
\end{proposition}
\begin{proof}
The first formula follows from $\max_{\mu_0\le b\le\mu_1}bs=\bar\mu s+\Delta_\mu|s|$. For the second write $B=\bar\mu I+Y$ with $Y=Y^T$ and $\|Y\|_2\le\Delta_\mu$. Cauchy--Schwarz gives the upper bound. If $p,q\ne0$, the reflection $R$ that maps $q/|q|$ to $p/|p|$ is symmetric and orthogonal, and $Y=\Delta_\mu R$ attains the bound.
\end{proof}
The scalar class acts only through the sign of $p^Tq$. The full tensor class can also turn the flux, so its envelopes are at least as large and its conditions are more restrictive. If a fixed positive definite matrix $C$ describes a known anisotropy, the classes $\{bC\}$ and $\{\mu_0C\preceq B\preceq\mu_1C\}$ are covered by replacing $p,q$ with $C^{1/2}p,C^{1/2}q$.

\subsection{Quadrature}\label{sec:quad}
Suppose that volume integrals on each cell $K$ are computed by a quadrature rule with positive weights $\varpi_{K,\ell}$ and nodes $x_{K,\ell}$ in the interior of $K$. The fields in $\Cl$ are then defined at these nodes, and their bounds are also required there. We require that the rule controls the gradient energy, that is, for some $c_Q>0$
\begin{equation}\label{qcoercivity}
 \sum_{K,\ell}\varpi_{K,\ell}|\grad v_h(x_{K,\ell})|^2\ge c_Q\|\grad v_h\|_{L^2(\Omega)}^2\qquad(v_h\in V_h^0).
\end{equation}
This holds with $c_Q=1$ if $|\grad v_h|^2$ is integrated exactly. Examples are the barycentre rule on simplices, tensor Gauss rules with at least two points per direction on boxes, and a positive rule of degree two on the base combined with two-point Gauss in the vertical direction on prisms. The one-point rule on boxes can violate \eqref{qcoercivity}. Load and boundary integrals are assumed to be exact. A positive quadrature of the load is also allowed if the load has the required sign at the nodes. These conventions preserve the row sums and the signs of the loads.

\begin{proposition}[Quadrature envelopes]\label{quad}
Under these assumptions, Theorem~\ref{exact} holds for the quadrature entries if the volume integral in \eqref{envelope} is replaced by the quadrature sum. The suprema are attained by $C^\infty$ fields in $\Cl$.
\end{proposition}
\begin{proof}
The upper bound follows from the pointwise bounds and the positivity of the weights. For attainment, a smooth field has to match prescribed values only at finitely many interior points $x_\ell$. Choose maximizing values $B_\ell\in\Bset$, disjoint balls around the points $x_\ell$ inside the cells, and cut-off functions $\chi_\ell$ supported in these balls with $0\le\chi_\ell\le1$ and $\chi_\ell(x_\ell)=1$. For any $B_0\in\Bset$, the field $(1-\sum_\ell\chi_\ell)B_0+\sum_\ell\chi_\ell B_\ell$ is smooth, takes values in $\Bset$ by convexity, and equals $B_\ell$ at $x_\ell$. The drift is constructed in the same way.
\end{proof}
A quadrature envelope is exact for its own rule. It is not a bound for exact integration, because the positive parts in $S_{\Bset}$ are not polynomials.

\subsection{Nonpositive envelopes imply the maximum principle}
If all envelopes are strictly negative, all interacting entries are negative for every field and Lemma~\ref{lem:matrix} applies. The case of equality needs an additional argument when a drift is present. An entry can then vanish, and the matrix graph may lose the paths to the Dirichlet boundary. The next theorem shows that this cannot happen. The reason is that the drift would have to point in two incompatible directions in the same cell.

\begin{theorem}[Uniform DMP, including equality]\label{thm:borderline}
Suppose that all assembled offdiagonal envelopes in the free rows are nonpositive, including those in Dirichlet columns. Then, for every field in $\Cl$, the frozen problem is uniquely solvable and satisfies the DMP \eqref{eq:DMP}. The same holds for quadrature under the assumptions of Subsection~\ref{sec:quad}.
\end{theorem}
\begin{proof}
All offdiagonal entries in the free rows are nonpositive. For $\omega=0$ the claim is Lemma~\ref{lem:matrix}. Let $\omega>0$. We show that every free node has a strictly negative path to a Dirichlet node.

\emph{Step 1: vanishing entries.} Suppose that the set $\mathcal N$ of free nodes without such a path is not empty. If $P\in\mathcal N$ and $V\notin\mathcal N$, then $a_{PV}<0$ is impossible, since $P$ would have a path through $V$. Hence $a_{PV}=0$.

\emph{Step 2: choice of a cell.} Follow a chain of facet-adjacent cells from a Dirichlet facet to the first cell $K$ with a vertex in $\mathcal N$. The facet through which the chain enters $K$ has no vertex in $\mathcal N$. Choose $P\in K\cap\mathcal N$ and an edge $QR$ of this facet (Figure~\ref{fig:drift-equality}(a)).

\begin{figure}[!htbp]
\centering
\includegraphics[width=363.77bp]{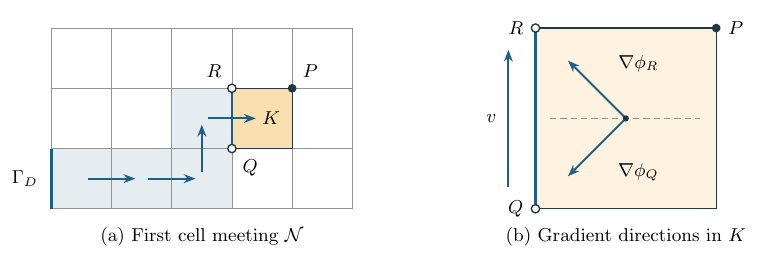}
\caption{The equality argument in Theorem~\ref{thm:borderline}. (a) The arrows follow adjacent cells from $\Gamma_D$ to the first cell $K$ with a node $P\in\mathcal N$. The nodes $Q,R$ of the entrance facet are not in $\mathcal N$. (b) If the entries $a_{PQ}$ and $a_{PR}$ both vanished, the drift would have to be parallel to $\nabla\phi_Q$ and to $\nabla\phi_R$. These gradients have opposite projections on $v=R-Q$.}\label{fig:drift-equality}
\end{figure}

\emph{Step 3: incompatible drift directions.} Let $V\in\{Q,R\}$. By Step~1 and the hypothesis,
\[
 0=a_{PV}=\sum_{K'}a^{K'}_{PV}\le\sum_{K'}E^{K'}_{PV}\le0 .
\]
Each difference $E^{K'}_{PV}-a^{K'}_{PV}$ is nonnegative, so $a_{PV}^K=E_{PV}^K$. In particular, the drift term on $K$ is maximal, that is,
\[
 \int_K\phi_P(\omega|\grad\phi_V|-\w\cdot\grad\phi_V)\dd x=0.
\]
Since $\phi_P>0$ in the interior of $K$, equality in the Cauchy--Schwarz inequality gives $\w=\omega\grad\phi_Q/|\grad\phi_Q|=\omega\grad\phi_R/|\grad\phi_R|$ almost everywhere in $K$. However, with $v=R-Q$ we have $v\cdot\grad\phi_Q<0<v\cdot\grad\phi_R$ in the interior of $K$ (Figure~\ref{fig:drift-equality}(b)). On a simplex these two derivatives are $-1$ and $1$. On boxes and prisms they are $-1$ and $1$ times a positive function of the remaining coordinates. This is a contradiction. For quadrature the same argument applies at every node.

Hence $\mathcal N=\varnothing$, and Lemma~\ref{lem:matrix} applies.
\end{proof}

\begin{corollary}[Nonlinear problem]\label{nonlinear-existence}
Let Assumption~\ref{ass:main} hold with $\mathbf B(x,\xi,\eta)\in\Bset$, and let the hypothesis of Theorem~\ref{thm:borderline} hold. Then the nonlinear discrete problem has at least one solution for every load and every trace. If $f,\gamma\le0$, every solution satisfies the DMP \eqref{eq:DMP}.
\end{corollary}
\begin{proof}
The DMP for a solution $u_h$ follows from Theorem~\ref{thm:borderline} by freezing at $u_h$. For existence we first show that the frozen matrices are uniformly invertible. The set of admissible fields is bounded, convex and closed in the product of the $L^2$ coefficient spaces, hence weakly compact~\cite[Chapter 3]{Bre11}. The entries \eqref{eq:entries} are weakly continuous linear functionals of the fields. The set of matrix pairs $(\mathbf A,\tilde{\mathbf A})$ generated by $\Cl$ is therefore compact. For quadrature, the volume samples range over a finite product of compact sets. All these matrices $\mathbf A$ are nonsingular by Theorem~\ref{thm:borderline}, so $\|\mathbf A^{-1}\|$ and $\|\tilde{\mathbf A}\|$ are uniformly bounded.

For a fixed trace vector $\mathbf c_\partial$ let $\Phi(\mathbf c)=\mathbf A^{-1}(\mathbf F-\tilde{\mathbf A}\mathbf c_\partial)$, where the matrices are frozen at the function with nodal values $(\mathbf c,\mathbf c_\partial)$. The map $\Phi$ is continuous by the continuity of the coefficients and dominated convergence, and it is bounded. Brouwer's theorem gives a fixed point, which is a discrete solution.
\end{proof}
We do not claim uniqueness or the convergence of an iteration.

\subsection{Stars show that the criterion is sharp}\label{sec:stars}
Let $\mathfrak M$ be a family of meshes as in Section~\ref{sec:model}. We say that $(\Cl,\mathfrak M)$ has the \emph{uniform DMP guarantee} if for every mesh in $\mathfrak M$, every field in $\Cl$, all $f\le0$ and $\gamma\le0$ and every trace $g_h$, the frozen problem is uniquely solvable and satisfies \eqref{eq:DMP}.

\begin{figure}[!htbp]
\centering
\includegraphics[width=423.90bp]{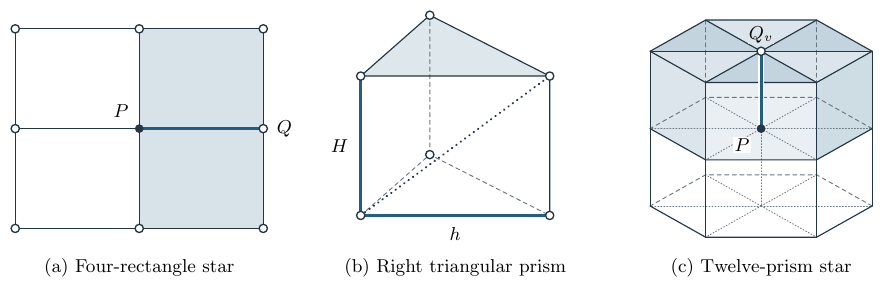}
\caption{Stars. (a) Four rectangles around $P$. The two shaded rectangles contribute to $a_{PQ}$. (b) A prism with base length $h$ and height $H$. The dotted diagonal joins a cross-layer pair. (c) Twelve prisms around $P$. The six shaded prisms contribute to the vertical pair $PQ_v$.}\label{fig:patches}
\end{figure}

For a free vertex $P$, the \emph{star} $\mathcal S_P$ is the union of the cells that contain $P$. In the \emph{star problem} we impose Robin conditions on the boundary facets of $\mathcal S_P$ that contain $P$ and Dirichlet conditions on all other boundary facets. We require that $\mathcal S_P$ is a Lipschitz domain and connected through facets. This is always the case for an interior vertex. Every vertex $Q\ne P$ of the star lies on a facet that does not contain $P$. Such a facet belongs to only one cell of the star, because two adjacent cells containing $P$ would lie on the same side of it. Hence all vertices except $P$ are Dirichlet nodes, and \emph{$P$ is the only free node} (Figure~\ref{fig:patches}).

With a single free node, the discrete problem is one scalar equation. A positive entry then translates directly into a violation.

\begin{lemma}[Violation on a star]\label{star}
Let $Q\ne P$ be a vertex of a star $\mathcal S_P$ as above, and suppose that the assembled envelope of the pair $(P,Q)$ is positive. Then there are $C^\infty$ coefficients in $\Cl$, a source $f\in\{0,-1\}$, $\gamma=0$ and nonpositive data $g_h$ such that the solution of the star problem satisfies $u_h(P)>0$. Consequently, if a family $\mathfrak M$ contains the stars of its free vertices, with the boundary conditions of the star problem, then $(\Cl,\mathfrak M)$ has the uniform DMP guarantee if and only if all assembled offdiagonal envelopes in the free rows are nonpositive.
\end{lemma}
\begin{proof}
Theorem~\ref{exact} or Proposition~\ref{quad} gives smooth coefficients in $\Cl$ with $a_{PQ}>0$. For $\gamma=0$ the only equation is
\[
 a_{PP}\,u_h(P)=\int f\phi_P\dd x-\sum_{V\ne P}a_{PV}\,g_h(V).
\]
If $a_{PP}>0$, take $f=0$, $g_h(Q)=-1$ and $g_h=0$ at the other nodes. Then $u_h(P)=a_{PQ}/a_{PP}>0$. For $\w=0$ this is always the case. With drift, $a_{PP}$ can be negative or zero. If $a_{PP}<0$, take $f=-1$ and $g_h=0$, which gives $u_h(P)>0$ as well. If $a_{PP}=0$, replace $\w$ by $\theta\w$ with $\theta<1$. The entries are affine functions of $\theta$, and $a_{PP}$ is positive at $\theta=0$ and zero at $\theta=1$. For $\theta$ close to one, both $a_{PP}$ and $a_{PQ}$ are thus positive and the first case applies.

For the second claim, sufficiency is Theorem~\ref{thm:borderline}. For necessity, let an assembled envelope for $(P,Q)$ be positive on a mesh in $\mathfrak M$. All cells that contribute to $a_{PQ}$ belong to $\mathcal S_P$. The boundary facets of the star that contain $P$ are boundary facets of the mesh and lie on $\Gamma_N$, since $P$ is free. On all other facets of the star $\phi_P=0$. Hence the star has the same envelope, and the first part gives a violation on a member of $\mathfrak M$.
\end{proof}

\subsection{Two-step paths and double stars}\label{sec:paths}
On a star every positive entry causes a violation. On a larger mesh a positive entry $a_{PQ}$ can be harmless. Let $R$ be a free node with $a_{PR}<0$ and $a_{RQ}<0$. Eliminating the unknown at $R$ replaces $a_{PQ}$ by the \emph{condensed entry}
\begin{equation}\label{eq:condensed}
 a_{PQ}-\frac{a_{PR}\,a_{RQ}}{a_{RR}} .
\end{equation}
The second term is the contribution of the two-step path $P\to R\to Q$, and it has the correct sign. We show that nonpositive condensed entries give the DMP, with an additional factor for steps that are shared by two paths, that the condition without this factor is necessary if $P$ and $R$ are the only free nodes, and that condensed entries can be bounded by envelopes. We consider pure diffusion.

To every ordered pair $(P,Q)$ of nodes with $P$ free whose entry is positive for some field in the class we assign a free node $R\ne P,Q$. The path $P\to R\to Q$ has the first step $(P,R)$ and the second step $(R,Q)$. For an ordered pair $(V,W)$ let $n_{VW}=2$ if it is the first step of one assigned path and the second step of another, and $n_{VW}=1$ otherwise.

\begin{lemma}[Path criterion]\label{lem:path}
Consider pure diffusion and a convex class that contains a field without positive offdiagonal entries in the free rows. Suppose that for every field in the class and every positive entry $a_{PQ}$ in a free row, the assigned node $R$ satisfies
\begin{equation}\label{eq:pathcond}
 a_{PR}<0,\qquad a_{RQ}<0,\qquad n_{PR}\,n_{RQ}\;a_{PQ}\,a_{RR}\le a_{PR}\,a_{RQ}.
\end{equation}
Then $\mathbf A^{-1}\ge0$, $-\mathbf A^{-1}\tilde{\mathbf A}\ge0$ and the DMP holds for every field in the class. The same holds for quadrature under the assumptions of Subsection~\ref{sec:quad}.
\end{lemma}
\begin{proof}
The idea is to write the matrix as a product of two factors, one for the first and one for the second steps, minus a nonnegative remainder. We append the equations for the Dirichlet nodes and write the matrix of the full system as
\begin{equation}\label{eq:augmented}
 \mathcal A=\begin{pmatrix}\mathbf A&\tilde{\mathbf A}\\0&\mathbf I\end{pmatrix}=D-L+A_+,
\end{equation}
where $D$ is the diagonal, $L\ge0$ contains the absolute values of the negative offdiagonal entries and $A_+\ge0$ the positive ones. We split $L=L_1+L_2$. An entry of $L$ belongs to $L_1$ if its pair is only used as a first step, it is divided in halves if the pair is used as a first and as a second step, and it belongs to $L_2$ otherwise. By \eqref{eq:pathcond}, $(L_1D^{-1}L_2)_{PQ}\ge a_{PQ}$ for every positive entry, so $\mathcal R:=L_1D^{-1}L_2-A_+\ge0$. With $\mathcal M:=D-L_1$ we obtain the splitting of Lorenz~\cite{Lor77}
\begin{equation}\label{eq:lorenz}
 \mathcal A=\mathcal MD^{-1}(D-L_2)-\mathcal R .
\end{equation}

\emph{Step 1: if $\mathcal M$ is a nonsingular M-matrix, then $\mathcal A^{-1}\ge0$.} The matrix $\mathcal T:=\mathcal M^{-1}\mathcal A=\mathbf I-D^{-1}L_2-\mathcal M^{-1}\mathcal R$ has nonpositive offdiagonal entries, and $\mathcal T\mathbf1=\mathcal M^{-1}(\mathcal A\mathbf1)\ge0$, because $\mathcal A\mathbf1$ has zero free and unit boundary entries. For $\varepsilon>0$ the matrix $\mathcal T+\varepsilon\mathbf I$ is strictly diagonally dominant and has a nonnegative inverse. Since $\mathbf A$ is symmetric positive definite, $\mathcal T$ is nonsingular, and $\varepsilon\to0$ gives $\mathcal T^{-1}\ge0$. Hence $\mathcal A^{-1}=\mathcal T^{-1}\mathcal M^{-1}\ge0$.

\emph{Step 2: $\mathcal M$ is a nonsingular M-matrix.} Since $\mathcal M=D(\mathbf I-D^{-1}L_1)$ with $D^{-1}L_1\ge0$, this holds if and only if the spectral radius of $D^{-1}L_1$ is less than one~\cite{BP94}. For the field without positive entries, $\mathcal A$ is a nonsingular M-matrix and $\mathcal M\ge\mathcal A$ has nonpositive offdiagonal entries, so $\mathcal M$ is one as well~\cite{BP94}. Join this field to a given one by a segment in the class. The paths are assigned once for the whole class, so $D$, $L_1$ and the spectral radius are continuous along the segment. If the claim is false, there is a first field on the segment at which the spectral radius equals one. By the Perron--Frobenius theorem $y^T\mathcal M=0$ for some $y\ge0$, $y\ne0$~\cite{BP94}. By \eqref{eq:lorenz}, $y^T\mathcal A=-y^T\mathcal R\le0$. Step~1 applies before this field and $\mathcal A$ stays nonsingular, so $\mathcal A^{-1}\ge0$ holds at this field too by continuity. Hence $y^T=(y^T\mathcal A)\mathcal A^{-1}\le0$, a contradiction.

\emph{Step 3: conclusion.} The inequality $\mathcal A^{-1}\ge0$ means $\mathbf A^{-1}\ge0$ and $-\mathbf A^{-1}\tilde{\mathbf A}\ge0$. The row sums give $-\mathbf A^{-1}\tilde{\mathbf A}\mathbf1=\mathbf1$. For $\mathbf F\le0$ and boundary values $g_j$ we conclude $\mathbf c=\mathbf A^{-1}\mathbf F-\mathbf A^{-1}\tilde{\mathbf A}\mathbf c_\partial\le(\max_jg_j)\mathbf1$, which is the DMP. For quadrature, $\mathbf A$ is positive definite by \eqref{qcoercivity}, and the sampled fields again form a convex set.
\end{proof}
If every step is shared, \eqref{eq:pathcond} contains the factor $4$. Korotov, K\v{r}\'{i}\v{z}ek and Neittaanm\"aki~\cite[(26)]{KKN01} use an inequality of this type for the Poisson equation on tetrahedra, with a sum over several paths. Their proof is based on a criterion of Bramble and Hubbard~\cite{BH64}. In~\cite{KKN01} the positive entries come from slightly obtuse angles. Here they come from the coefficient, and the class provides the continuity argument in Step~2, so the factors need no separate check. Without shared steps the factor is one, and the inequality is then also necessary on patches with only two free nodes, as the next lemma shows.

\begin{lemma}[Double stars]\label{doublestar}
Let $P$ and $R$ be neighbours such that $P$ and $R$ are the only vertices in the interior of the union of the cells that contain $P$ or $R$. On this \emph{double star} impose Dirichlet conditions on the whole boundary. For a boundary vertex $Q$, zero load and $g_h=-\phi_Q$, the solution satisfies
\begin{equation}\label{eq:doublestar}
 u_h(P)=\frac{a_{PQ}\,a_{RR}-a_{PR}\,a_{RQ}}{a_{PP}\,a_{RR}-a_{PR}^2}.
\end{equation}
Hence the DMP fails on the double star if the condensed entry \eqref{eq:condensed} is positive for some field in the class.
\end{lemma}
\begin{proof}
The free unknowns satisfy a $2\times2$ system with the right-hand side $(a_{PQ},a_{RQ})$. Cramer's rule gives \eqref{eq:doublestar}, and the denominator is positive because $\mathbf A$ is positive definite.
\end{proof}

The condensed entry is not linear in the coefficient. It can still be controlled by envelopes, if one admits combinations of basis functions. Let $a(\cdot,\cdot)$ be the bilinear form of the diffusion term. For finite element functions $v,w$ let $\mathcal E(v,w)$ be the largest value of $a(v,w)$ over the class. As in Theorem~\ref{exact}, it is obtained by maximizing the integrand at each point. The condensed entry \eqref{eq:condensed} equals $a(\phi_P,\phi_Q+\theta\phi_R)$ with ${\theta=-a_{RQ}/a_{RR}}$. Since $\theta$ depends on the coefficient, the next lemma works with two fixed values instead.

\begin{lemma}[Envelopes for paths]\label{pathenvelope}
Let $0<\theta_0\le\theta_1$ and $\nu\ge0$ satisfy
\begin{equation}\label{eq:pathenvelope}
\begin{aligned}
 \mathcal E(\phi_R,\phi_Q+\theta_0\phi_R)&\le0, &\qquad \mathcal E(\phi_P+\nu\phi_R,\phi_Q+\theta_0\phi_R)&\le0,\\
 \mathcal E(\phi_P,\phi_Q+\theta_1\phi_R)&\le0, & \mathcal E(\phi_P+\nu\phi_R,\phi_Q+\theta_1\phi_R)&\le0 .
\end{aligned}
\end{equation}
Then every field in the class with $a_{PQ}>0$ satisfies $a_{PR}<0$, $a_{RQ}<0$ and $a_{PQ}a_{RR}\le a_{PR}a_{RQ}$. If $\theta_0=\theta_1$, the two conditions on the left suffice.
\end{lemma}
\begin{proof}
Let $a_{PQ}>0$ and $\theta=-a_{RQ}/a_{RR}$, so that $a(\phi_R,\phi_Q+\theta\phi_R)=0$. We have to show that $a_{PQ}+\theta a_{PR}\le0$. The first condition on the left gives $\theta\ge\theta_0>0$. Suppose first that $\theta<\theta_1$. The function $s\mapsto a(\phi_P+\nu\phi_R,\phi_Q+s\phi_R)$ is affine and nonpositive at $\theta_0$ and $\theta_1$, hence also at $\theta$, where its value is $a_{PQ}+\theta a_{PR}$. If $\theta\ge\theta_1$, the second condition on the left gives $0<a_{PQ}\le-\theta_1a_{PR}\le-\theta a_{PR}$. In both cases $a_{PR}<0$.
\end{proof}

\section{Simplicial meshes: one inequality per edge}\label{sec:simplex}
For which simplicial meshes does the DMP hold for \emph{every} coefficient within given bounds? For a prescribed coefficient, the entry formulas are classical~\cite{KK05,XZ99}, and sufficient mesh conditions are known for anisotropic tensors~\cite{Hua11}, also with drift and reaction~\cite{LHQ14}. The conditions of~\cite{BKK25,Bah24} are uniform in the coefficient but require acute meshes. They do not include drift, and~\cite[Theorem~4.6]{BKK25} treats a Robin term for constant diffusion. For general coefficients, \cite{WZ12} requires $O(h^\alpha)$-acute meshes. All of these conditions are sufficient ones.

Theorem~\ref{thm:edge} gives one inequality per edge and free endpoint that is sufficient for the DMP on every mesh and necessary on families containing stars. The two inequalities of an edge with two free endpoints differ only in the drift term. It covers scalar and tensor diffusion together with drift, reaction and Robin terms, includes equality, and does not require acute angles. For pure diffusion in two dimensions the inequality depends only on $\kappa$ and the two angles opposite the edge (Corollary~\ref{cor:edge2d}). Theorem~\ref{thm:tripath} goes beyond this criterion on larger triangulations.

\subsection{The edge criterion}
Let $\Th$ be a conforming simplicial mesh. For a simplex $K$ with vertices $P_0,\dots,P_d$ let $h_K=\diam K$, let $h_l^K$ be the height from $P_l$ and $F_l^K$ the facet opposite $P_l$. Let $\alpha_{ij}^K$ be the dihedral angle between $F_i^K$ and $F_j^K$. For $d=2$ this is the angle at the third vertex, opposite the edge $P_iP_j$. Let $K_{ij}$ be the $(d-2)$-face spanned by the vertices other than $P_i,P_j$, with $\meas_0:=1$. We use~\cite{FHK11,KKN01,XZ99}
\begin{equation}\label{eq:gradP1}
|\nabla\phi_i|=\frac{1}{h_i^K},\qquad \nabla\phi_i\cdot\nabla\phi_j=-\frac{\cos\alpha^K_{ij}}{h_i^Kh_j^K},\qquad
\frac{\meas(K)}{h_i^Kh_j^K}=\frac{\meas_{d-2}(K_{ij})}{d(d-1)\sin\alpha^K_{ij}} ,
\end{equation}
the last identity being the cotangent formula~\cite{XZ99}. With \eqref{scalar} and \eqref{tensor}, the largest diffusion integrand on $K$ is $\mathcal D(\alpha_{ij}^K)/(h_i^Kh_j^K)$, where
\begin{equation}\label{eq:Dalpha}
 \mathcal D(\alpha)=\begin{cases}-\bar\mu\cos\alpha+\Delta_\mu|\cos\alpha|&\text{(scalar class $\{bI\}$)},\\ -\bar\mu\cos\alpha+\Delta_\mu&\text{(tensor class $\{\mu_0I\preceq B\preceq\mu_1I\}$)}.\end{cases}
\end{equation}

\begin{theorem}[Sharp edge criterion]\label{thm:edge}
Consider the scalar or the tensor class with $|\w|\le\omega$, $0\le r\le\beta$ and $0\le z\le\zb$.
\begin{enumerate}[label=(\roman*),leftmargin=*]
\item \emph{Envelope.} The largest value of the local entry $a_{ij}^K$, $i\ne j$, is
\begin{equation}\label{eq:simplexenv}
E^K_{ij}=\frac{\meas_{d-2}(K_{ij})}{d(d-1)}\,\frac{\mathcal D(\alpha_{ij}^K)}{\sin\alpha^K_{ij}}+\frac{\omega\meas_{d-1}(F_j^K)}{d(d+1)}+\frac{\beta\meas(K)}{(d+1)(d+2)}+\zb\sum_{F}\frac{\meas_{d-1}(F)}{d(d+1)},
\end{equation}
where the last sum runs over the facets $F\subset\overline{\Gamma_N}$ of $K$ containing $P_i$ and $P_j$. Constant coefficients on $K$ attain it.
\item \emph{Sufficiency.} Suppose that for every free vertex $P$ and every neighbour $Q$
\begin{equation}\label{eq:edgecrit}
 \mathcal E_{PQ}:=\sum_{K\supset\{P,Q\}}E^K_{PQ}\le0 .
\end{equation}
Then the DMP holds for every coefficient field in the class. Under Assumption~\ref{ass:main} it holds for every solution of the nonlinear discrete problem.
\item \emph{Necessity on stars.} If $\mathcal E_{PQ}>0$ for a free vertex $P$ whose star is as in Subsection~\ref{sec:stars}, for example any interior vertex, then smooth admissible coefficients and nonpositive data violate the DMP on $\mathcal S_P$. On a family containing the stars of its free vertices, \eqref{eq:edgecrit} is therefore equivalent to the uniform DMP guarantee.
\item \emph{Necessity on the given mesh.} Let $\omega=0$, and let $Q$ be a Dirichlet vertex that shares simplices with exactly one free vertex $P$. If $\mathcal E_{PQ}>0$, then an admissible coefficient with zero load and nonpositive Dirichlet data violates the DMP on $\Th$ itself.
\end{enumerate}
\end{theorem}
\begin{proof}
(i) The first term follows from \eqref{eq:gradP1}. The drift contribution is
\[
 \omega\int_K\phi_i|\grad\phi_j|\dd x
 =\frac{\omega\meas(K)}{(d+1)h_j^K}
 =\frac{\omega\meas_{d-1}(F_j^K)}{d(d+1)},
\]
since $\meas(K)=h_j^K\meas_{d-1}(F_j^K)/d$. The reaction and Robin terms follow from $\int_K\phi_i\phi_j=\meas(K)/((d+1)(d+2))$ and $\int_F\phi_i\phi_j=\meas_{d-1}(F)/(d(d+1))$~\cite{FHK11}. The gradients are constant on $K$, so constant maximizing coefficients attain the envelope.

(ii) and (iii) are Theorem~\ref{thm:borderline}, Corollary~\ref{nonlinear-existence} and Lemma~\ref{star}.

(iv) By Theorem~\ref{exact} there is an admissible field with $\w=0$ and $a_{PQ}=\mathcal E_{PQ}>0$. In the column of $Q$, the only nonzero entry in a free row is $a_{PQ}$. For zero load and the boundary datum $-\phi_Q$, the free part of the solution is therefore $\mathbf A^{-1}\tilde{\mathbf A}e_Q=a_{PQ}\mathbf A^{-1}e_P$. Its value at $P$ is positive, because $\mathbf A$ is symmetric positive definite.
\end{proof}

\subsection{Contrast-dependent Delaunay conditions}
\begin{figure}[!htbp]
\centering
\includegraphics[width=389bp]{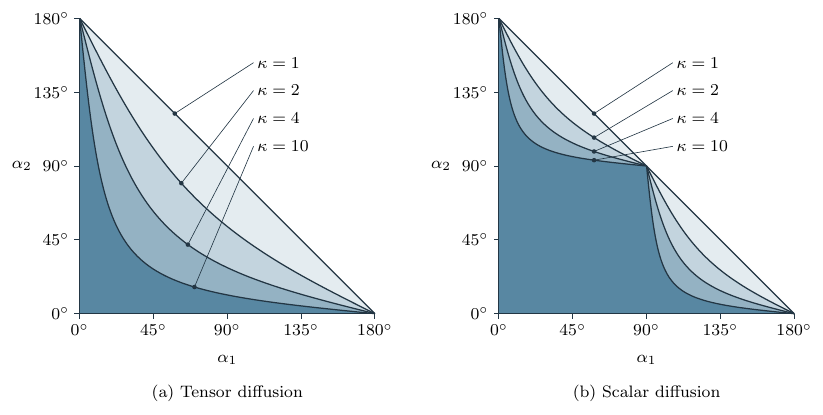}
\caption{Angles $\alpha_1,\alpha_2$ opposite an interior edge that are admissible at contrast $\kappa$, for pure diffusion. Each curve bounds the region admissible at its contrast, and the regions shrink as $\kappa$ grows. (a) The tensor condition \eqref{eq:halfangle}. (b) The scalar condition \eqref{eq:cotcrit}, which always admits two nonobtuse angles. At $\kappa=1$ both are the Delaunay condition $\alpha_1+\alpha_2\le\pi$.}\label{fig:angles}
\end{figure}

In two dimensions $\meas_0(K_{ij})=1$, and the diffusion part of \eqref{eq:simplexenv} depends only on the angle opposite the edge. Figure~\ref{fig:angles} shows the resulting regions of admissible angles.

\begin{corollary}[Two dimensions]\label{cor:edge2d}
Let $d=2$. For an edge $PQ$ with $P$ free, let $K_m$ be the incident triangles, $R_m$ their third vertices and $\alpha_m$ their angles opposite $PQ$. Then
\begin{equation}\label{eq:edge2dfull}
 \mathcal E_{PQ}=\sum_m\left(\frac{\mathcal D(\alpha_m)}{2\sin\alpha_m}+\frac{\omega|PR_m|}{6}+\frac{\beta|K_m|}{12}\right)+\frac{\zb|PQ|}{6}\,[PQ\subset\overline{\Gamma_N}].
\end{equation}
For pure diffusion, the condition $\mathcal E_{PQ}\le0$ on an interior edge is equivalent to
\begin{align}
 \tan\frac{\alpha_1}2\,\tan\frac{\alpha_2}2&\le\frac1\kappa &&\text{(tensor class)},\label{eq:halfangle}\\
 g_\kappa(\alpha_1)+g_\kappa(\alpha_2)&\ge0 &&\text{(scalar class)},\label{eq:cotcrit}
\end{align}
where $g_\kappa(\alpha)=\cot\alpha$ for $\alpha\le\pi/2$ and $g_\kappa(\alpha)=\kappa\cot\alpha$ otherwise. If $\alpha_1+\alpha_2\le\pi$, the largest admissible contrasts are
\begin{equation}\label{eq:kappaedge}
 \kappa_{PQ}^{\rm tens}=\cot\frac{\alpha_1}2\,\cot\frac{\alpha_2}2,\qquad
 \kappa_{PQ}^{\rm scal}=\begin{cases}\infty,&\alpha_1,\alpha_2\le\pi/2,\\ \cot\alpha_1/|\cot\alpha_2|,&\alpha_1<\pi/2<\alpha_2,\end{cases}
\end{equation}
up to exchanging $\alpha_1$ and $\alpha_2$. If $\alpha_1+\alpha_2>\pi$, no contrast is admissible. On a boundary edge the single angle must satisfy $\alpha\le2\arctan(\kappa^{-1/2})$ (tensor) or $\alpha\le\pi/2$ (scalar).
\end{corollary}
\begin{proof}
Formula \eqref{eq:edge2dfull} is \eqref{eq:simplexenv} for $d=2$, and \eqref{eq:cotcrit} is its scalar diffusion part. For the tensor class put $t_m=\tan(\alpha_m/2)$. Then $\cot\alpha_m=(1-t_m^2)/(2t_m)$ and $1/\sin\alpha_m=(1+t_m^2)/(2t_m)$, so
\[
 -\sum_{m}\frac{\mathcal D(\alpha_m)}{\sin\alpha_m}
 =\sum_m\frac{\mu_0-\mu_1t_m^2}{2t_m}
 =\frac{t_1+t_2}2\Bigl(\frac{\mu_0}{t_1t_2}-\mu_1\Bigr),
\]
which is nonnegative exactly when \eqref{eq:halfangle} holds. Solving \eqref{eq:halfangle} and \eqref{eq:cotcrit} for $\kappa$ gives \eqref{eq:kappaedge}. For $\alpha_1+\alpha_2>\pi$ both conditions fail at $\kappa=1$. A single triangle gives $\mu_0\ge\mu_1t^2$ (tensor) or $\cot\alpha\ge0$ (scalar).
\end{proof}

At $\kappa=1$ both conditions are the Delaunay condition $\alpha_1+\alpha_2\le\pi$~\cite{XZ99,Hua11}. As $\kappa$ grows they separate. The scalar condition always admits nonobtuse angles and allows an obtuse angle opposite a sufficiently small one. The tensor condition excludes every fixed pair of angles for large $\kappa$. For example, opposite angles of $45^\circ$ and $100^\circ$ allow $\kappa_{PQ}^{\rm scal}\approx5.67$ but only $\kappa_{PQ}^{\rm tens}\approx2.03$.

Edges that barely satisfy the Delaunay condition are the critical ones. For fixed $\alpha_1$ and $\varepsilon=\pi-\alpha_1-\alpha_2\downarrow0$, \eqref{eq:kappaedge} gives
\[
 \kappa_{PQ}^{\rm scal}=1+\frac{2\varepsilon}{\sin2\alpha_1}+O(\varepsilon^2)\quad(\alpha_1<\pi/2),\qquad
 \kappa_{PQ}^{\rm tens}=1+\frac{\varepsilon}{\sin\alpha_1}+O(\varepsilon^2).
\]
Such an edge leaves almost no contrast in either class. This explains the small bounds for Delaunay meshes in Subsection~\ref{sec:num-tri}.

If a triangulation consists of translates of a triangle and of its point reflection, every interior edge faces two equal angles. The tensor condition \eqref{eq:halfangle} then says that the largest angle is at most $2\arctan(\kappa^{-1/2})$. This requires $\kappa\le3$, with $\kappa=3$ only for equilateral triangles. The bound $3$ is not universal. The star of the centroid in an equilateral triangle has $\alpha_1=\alpha_2=30^\circ$ on each interior edge and admits $\kappa\le\cot^2 15^\circ=7+4\sqrt3\approx13.93$.

\subsection{A mesh-size condition for acute meshes}
If drift, reaction or Robin terms are present, \eqref{eq:edgecrit} limits the mesh size. A simple explicit bound follows from estimating each element separately. By \eqref{eq:Dalpha}, the local diffusion envelope is nonpositive exactly when $\alpha_{ij}^K\le2\arctan(\kappa^{-1/2})$ (tensor) or $\alpha_{ij}^K\le\pi/2$ (scalar). Assume that all dihedral angles are at most $\alpha_0<\pi/2$, and put $\sigma_{\mathbf B}=\bar\mu\cos\alpha_0-\Delta_\mu$ (tensor class) or $\sigma_{\mathbf B}=\mu_0\cos\alpha_0$ (scalar class). We call a mesh $\vartheta$-regular if $h_l^K\ge\vartheta h_K$ for all heights.

\begin{corollary}[Mesh-size threshold]\label{cor:h0}
Assume $\sigma_{\mathbf B}>0$ and, if $\zb>0$, $\vartheta$-regularity. Let $\nu_N\le d-1$ be the maximal number of facets of an element on $\overline{\Gamma_N}$ that contain a common edge, and let $\hat\omega:=\omega+\nu_N\zb/\vartheta$ ($\hat\omega=\omega$ if $\zb=0$). If
\begin{equation}\label{eq:h0simplex}
h_K\le h_0:=\frac{2(d+1)\,\sigma_{\mathbf B}}{\hat\omega+\sqrt{\hat\omega^2+\frac{4(d+1)}{d+2}\,\sigma_{\mathbf B}\,\beta}}\qquad(h_0=\infty\text{ if }\hat\omega=\beta=0)
\end{equation}
for all cells $K$, then the DMP holds for every coefficient in the class.
\end{corollary}
\begin{proof}
By \eqref{eq:gradP1} and \eqref{eq:simplexenv}, the diffusion contribution is at most $-\meas(K)\sigma_{\mathbf B}/(h_i^Kh_j^K)$. For a facet $F$ opposite the vertex $P_k$ we have $\meas_{d-1}(F)/d=\meas(K)/h_k^K$, and regularity gives $1/h_k^K\le1/(\vartheta h_j^K)$. Hence
\[
 E^K_{ij}\le\meas(K)\left(-\frac{\sigma_{\mathbf B}}{h_i^Kh_j^K}
 +\frac{\hat\omega}{(d+1)h_j^K}+\frac{\beta}{(d+1)(d+2)}\right)
 \le\frac{\meas(K)}{h_j^Kh_K}\left(-\sigma_{\mathbf B}
 +\frac{\hat\omega h_K}{d+1}+\frac{\beta h_K^2}{(d+1)(d+2)}\right).
\]
The last bracket is nonpositive for $h_K\le h_0$, since $h_0$ is the positive root of the quadratic polynomial in $h_K$. Theorem~\ref{thm:borderline} gives the DMP.
\end{proof}
For scalar diffusion and $\omega=\zb=0$ this is~\cite[Theorems 4.1--4.2]{BKK25}. For $\beta=0$ it is the usual P\'eclet-type restriction~\cite{XZ99}. For the tensor class, $\sigma_{\mathbf B}>0$ restricts the contrast. The outward unit facet normals satisfy $0\le|\sum_i n_i|^2=d+1-2\sum_{i<j}\cos\alpha_{ij}^K$, so some cosine is at most $1/d$, and $\sigma_{\mathbf B}>0$ requires $\kappa<(d+1)/(d-1)$. Vertex lumping of the reaction and Robin terms removes their offdiagonal contributions~\cite{Fuj73,BKK08}.

\subsection{Beyond the edge criterion: two-step paths}\label{sec:tripath}
On a star the edge criterion is sharp. On a larger mesh it can be very pessimistic, since a single nearly cocircular edge determines the bound. We now apply the path criterion of Subsection~\ref{sec:paths}.

\begin{figure}[!htbp]
\centering
\includegraphics[width=332.4bp]{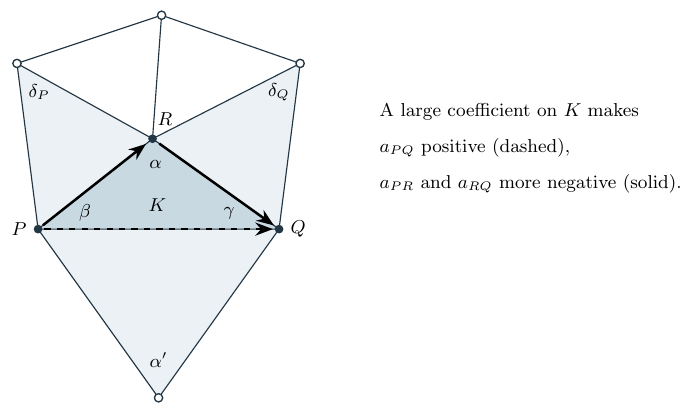}
\caption{Notation in Theorem~\ref{thm:tripath}. A large coefficient on $K=PQR$ makes $a_{PQ}$ positive if the angle $\alpha$ is obtuse. The same coefficient strengthens the path $P\to R\to Q$. The angles $\alpha'$, $\delta_P$ and $\delta_Q$ lie opposite $PQ$, $PR$ and $QR$ in the neighbouring triangles.}\label{fig:tripath}
\end{figure}

\paragraph{The mechanism} Suppose that $a_{PQ}>0$ is caused by a triangle $K=PQR$ with an obtuse angle at $R$ (Figure~\ref{fig:tripath}). The coefficient on $K$ that makes $a_{PQ}$ positive also strengthens the path $P\to R\to Q$. Within $K$ the path always wins. If $b_K$ is the mean value of $b$ on $K$, the cotangent formula and the identity $\cot\alpha\cot\beta+\cot\beta\cot\gamma+\cot\gamma\cot\alpha=1$ for the angles of $K$ give
\begin{equation}\label{eq:trianglepath}
 a^K_{PQ}\,a^K_{RR}-a^K_{PR}\,a^K_{RQ}=-\tfrac14\,b_K^2
\end{equation}
for every shape of the triangle. A positive condensed entry can thus only be caused by the neighbouring triangles.

\paragraph{The condition} Consider scalar diffusion with contrast $\kappa$ and full Dirichlet boundary. We call an edge with a free endpoint \emph{critical} if it violates the edge criterion, that is, if $\kappa>\kappa_{PQ}^{\rm scal}$. To every critical edge $PQ$ we assign an interior vertex $R$ of one of its two triangles, normally the vertex of the obtuse angle. The side $PR$ is \emph{shared} if some critical edge at $R$ is assigned the vertex $P$. We put $n_{PR}=2$ if $PR$ is shared and $n_{PR}=1$ otherwise.

Let $K=PQR$ have the angles $\alpha,\beta,\gamma$ at $R,P,Q$, and let $\alpha',\delta_P,\delta_Q$ be the angles in Figure~\ref{fig:tripath}. For a triangle $t$ at $R$ let $s_t$ be the sum of the cotangents of its two angles that are not at $R$. We write $s_K,s_P,s_Q$ for $K$ and its neighbours across $PR$ and $QR$, and $S_R$ for the sum of $s_t$ over the remaining triangles at $R$. With $g_\kappa$ from Corollary~\ref{cor:edge2d} put
\[
 e(\tau)=-\tau\cot\alpha-g_\kappa(\alpha'),\qquad u=\tau\cot\gamma+b_P\cot\delta_P,\qquad v=\tau\cot\beta+b_Q\cot\delta_Q .
\]
The \emph{path condition} for $PQ$ is that for all $\tau\in[1,\kappa]$ with $e(\tau)>0$ and all $b_P,b_Q\in\{1,\kappa\}$
\begin{equation}\label{eq:tripath}
 u\ge0,\qquad v\ge0,\qquad n_{PR}\,n_{QR}\;e(\tau)\bigl(\tau s_K+b_Ps_P+b_Qs_Q+\kappa S_R\bigr)\le uv .
\end{equation}
For given $b_P,b_Q$ this is a quadratic inequality in one variable $\tau$, so it can be checked exactly.

\begin{theorem}[Triangles beyond the edge criterion]\label{thm:tripath}
Consider pure scalar diffusion with $\mu_0\le b\le\mu_1$ and full Dirichlet boundary on a triangulation in which the two angles opposite each edge with a free endpoint satisfy $\alpha_1+\alpha_2\le\pi$.
\begin{enumerate}[label=(\alph*),leftmargin=*]
\item If every critical edge satisfies the path condition \eqref{eq:tripath}, then the DMP holds for every coefficient.
\item Suppose that $PR$ and $QR$ are not shared and that the triangles that contain $P$ or $R$ form a double star as in Lemma~\ref{doublestar}. If \eqref{eq:tripath} fails, the DMP fails on this double star for some coefficient.
\item Let $0<\theta_0\le\pi/3$ and $0<\eta<\pi$. There is a number $\kappa_1>1$ that depends only on $\theta_0$ and $\eta$ and has the following property. Suppose that all angles are at least $\theta_0$. Suppose also that whenever an edge with a free endpoint faces an obtuse angle, the vertex $R$ of this angle is interior and $\gamma+\delta_P\le\pi-\eta$, $\beta+\delta_Q\le\pi-\eta$. Then the DMP holds for $\kappa\le\kappa_1$.
\end{enumerate}
\end{theorem}
\begin{proof}
(a) Let $b=\mu_0\hat b$ with $1\le\hat b\le\kappa$, and let $\tau,b_P,b_Q\in[1,\kappa]$ be the mean values of $\hat b$ on $K$ and its neighbours across $PR$ and $QR$. The cotangent formula gives
\begin{equation}\label{eq:trientries}
 \frac2{\mu_0}a_{PQ}\le e(\tau),\qquad -\frac2{\mu_0}a_{PR}=u,\qquad -\frac2{\mu_0}a_{RQ}=v,\qquad \frac2{\mu_0}a_{RR}\le\tau s_K+b_Ps_P+b_Qs_Q+\kappa S_R .
\end{equation}
Let $a_{PQ}>0$. Then $PQ$ is critical and $e(\tau)>0$. The expressions $u$, $v$ and the difference of the two sides of \eqref{eq:tripath} are affine in $b_P$ and in $b_Q$ separately, so it suffices that \eqref{eq:tripath} holds for $b_P,b_Q\in\{1,\kappa\}$. We obtain $uv>0$ and $n_{PR}n_{QR}a_{PQ}a_{RR}\le a_{PR}a_{RQ}$. The assigned path is $P\to R\to Q$, and also $Q\to R\to P$ if $Q$ is free. First steps lead to the assigned vertex and second steps lead away from it. The pair $(P,R)$ can therefore be a second step only if $PR$ is shared, and the pair $(R,Q)$ can be a first step only if $QR$ is shared. The factors used here are thus at least those in \eqref{eq:pathcond}, and \eqref{eq:pathcond} holds. For constant $b$ there are no positive entries, because $\cot\alpha_1+\cot\alpha_2\ge0$ if $\alpha_1+\alpha_2\le\pi$. Lemma~\ref{lem:path} gives the DMP.

(b) Equality holds in \eqref{eq:trientries} if $\hat b$ takes the value $1$ or $\kappa$ on the triangle across $PQ$, according to the sign of $\cot\alpha'$, and $\kappa$ on the remaining triangles at $R$. If $e(\tau)>0$ and the last inequality in \eqref{eq:tripath} fails with $n_{PR}n_{QR}=1$, the condensed entry is positive and Lemma~\ref{doublestar} applies. The other two inequalities cannot fail alone. If the last inequality holds, then $uv>0$ on the convex set of fields with $a_{PQ}>0$, so $u$ and $v$ do not change sign there, and for $b_P=b_Q=\tau$ they are nonnegative by the assumption on the angles.

(c) All angles lie in $[\theta_0,\pi-2\theta_0]$, so their cotangents are at most $\cot\theta_0$ in absolute value. Edges that face no obtuse angle are not critical. To the other edges we assign the vertex of the obtuse angle $\alpha>\pi/2$. Then $\alpha'$, $\beta$ and $\gamma$ are acute, and $\cot\alpha'\ge-\cot\alpha$ gives $e(\tau)\le(\kappa-1)\cot\theta_0$. At most $2\pi/\theta_0$ triangles meet at $R$, so the bracket in \eqref{eq:tripath} is at most $4\pi\kappa\cot\theta_0/\theta_0$. Finally,
\[
 u\ge\cot\gamma+\cot\delta_P-(\kappa-1)\cot\theta_0=\frac{\sin(\gamma+\delta_P)}{\sin\gamma\sin\delta_P}-(\kappa-1)\cot\theta_0\ge m-(\kappa-1)\cot\theta_0
\]
with $m=\min\{\sin2\theta_0,\sin\eta\}>0$, and the same bound holds for $v$. Put $c_0=\cot\theta_0$. Since $n_{PR}n_{QR}\le4$, \eqref{eq:tripath} holds if $(\kappa-1)c_0<m$ and $16\pi\kappa(\kappa-1)c_0^2/\theta_0\le(m-(\kappa-1)c_0)^2$. This is the case for all $\kappa\le\kappa_1:=1+\min\{1,\,m/(2c_0),\,m^2\theta_0/(128\pi c_0^2)\}$, and (a) applies.
\end{proof}
Part (c) is the counterpart of~\cite[Theorem~3]{KKN01}, with contrasts slightly above one in place of angles slightly above $\pi/2$. It covers meshes for which the edge criterion gives nothing. If $PQR$ and its neighbour across $PQ$ have the same circumcircle and one of the two angles opposite $PQ$ is obtuse, then $\kappa_{PQ}^{\rm scal}=1$. The DMP nevertheless holds for all contrasts up to $\kappa_1$ if the edges next to $PQ$ satisfy the Delaunay condition with a margin. The gain can be considerable. On the Delaunay meshes in Subsection~\ref{sec:num-tri}, the guaranteed contrast rises from about $1.01$ to between $1.39$ and $2.52$.

\section{Rectangles and squares}\label{sec:rect}
On rectangles the gradients of the bilinear basis functions vary inside each cell, and so does the sign of their product. The coefficient can exploit this sign change. We first show that the problem can nevertheless be reduced to triangles. Throughout this section the diffusion is scalar, $\mathbf B=bI$ with $\mu_0\le b\le\mu_1$, and $z=0$. The drift is zero except in Subsection~\ref{sec:rectdrift}.

\subsection{A rectangle is an average of triangles}
\begin{figure}[!htbp]
\centering
\includegraphics[width=415.42bp]{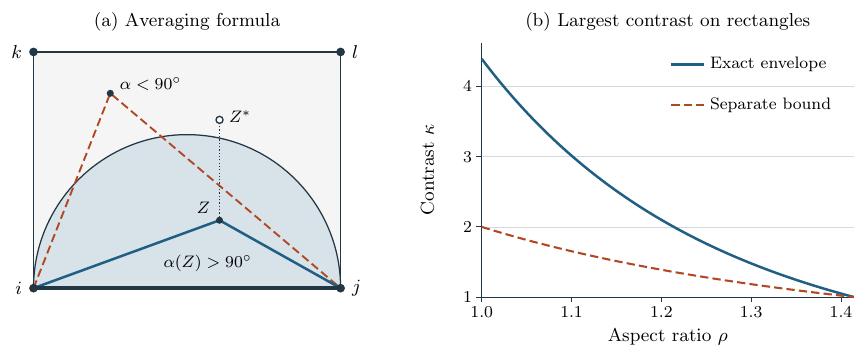}
\caption{(a) The averaging formula \eqref{eq:average}. Every point $Z$ contributes the entry of the triangle $ijZ$, with the value of the coefficient at the reflected point $Z^*$. The angle at $Z$ is obtuse if $Z$ lies in the half-disc (shaded) and acute above it. (b) Largest contrast on rectangles for pure diffusion with exact integration by Theorem~\ref{rectangle}, and the bound obtained by estimating each direction separately.}\label{fig:geometry}
\end{figure}

On a triangle the entry of the edge $ij$ is $-\frac12b\cot\alpha$, where $\alpha$ is the angle at the opposite vertex. The bilinear entry on a rectangle is an average of such entries, in which every point $Z$ of the cell takes the role of the opposite vertex (Figure~\ref{fig:geometry}(a)).

\begin{lemma}[Averaging formula]\label{positive}
Let $K$ be a rectangle with the edge $ij$, let $k$ and $l$ be the vertices next to $i$ and $j$, and let $H$ be its height over $ij$. For $Z\in K$ let $\alpha(Z)$ be the angle at $Z$ in the triangle $ijZ$, $h(Z)$ the distance from $Z$ to the line $ij$, and $Z^*$ the mirror image of $Z$ in the midline of $K$ parallel to $ij$. Then
\begin{equation}\label{eq:thales}
 \grad\phi_i\cdot\grad\phi_j\,(Z^*)=-\frac{(i-Z)\cdot(j-Z)}{|K|^2},\qquad
 \grad\phi_i\cdot\grad\phi_l\,(Z^*)=\frac{(j-Z)\cdot(k-Z)}{|K|^2},
\end{equation}
\begin{equation}\label{eq:average}
 \int_Kb\,\grad\phi_i\cdot\grad\phi_j=\int_K\Bigl(-\frac12\,b(Z^*)\cot\alpha(Z)\Bigr)\dd m(Z),\qquad \dd m(Z)=\frac{2h(Z)}{|K|H}\dd Z,
\end{equation}
where $m$ is a probability measure that gives more weight to points far from the edge $ij$.
\end{lemma}
\begin{proof}
Put $e=j-i$ and $f=k-i$, let $\mathbf J$ be the rotation by $90^\circ$, and assume $\det(e,f)=|K|$. For $X=i+se+tf$ we have $\grad s=-\mathbf Jf/|K|$ and $\grad t=\mathbf Je/|K|$, and $\phi_i=(1-s)(1-t)$, $\phi_j=s(1-t)$, $\phi_l=st$. If $X=Z^*$, then $Z=i+se+(1-t)f$. Differentiation gives
\[
 \grad\phi_i=-\frac{\mathbf J(j-Z)}{|K|},\qquad \grad\phi_j=\frac{\mathbf J(i-Z)}{|K|},\qquad \grad\phi_l=-\frac{\mathbf J(k-Z)}{|K|}\qquad\text{at }X=Z^*,
\]
and \eqref{eq:thales} follows, since $\mathbf J$ is an isometry. The triangle $ijZ$ has the area $\frac12|e|h(Z)$, so $(i-Z)\cdot(j-Z)=|e|\,h(Z)\cot\alpha(Z)$. With $|K|=|e|H$ and the substitution $X=Z^*$, which preserves areas, this gives \eqref{eq:average}. Finally, $\int_Kh=|e|H^2/2=|K|H/2$.
\end{proof}

The value $b(Z^*)$ can be chosen separately for every $Z$, so the largest entry on $K$ is the average of the largest entries on the triangles $ijZ$. For a triangle $K$ with the angle $\alpha$ opposite the edge $ij$ let $\mathcal M_K[g]=g(\alpha)$, and for a rectangle let $\mathcal M_K[g]=\int_Kg(\alpha(Z))\dd m(Z)$. For pure scalar diffusion, an interior edge has a nonpositive envelope if and only if its two cells satisfy
\begin{equation}\label{eq:unified}
 \mathcal M_{K_1}[g_\kappa]+\mathcal M_{K_2}[g_\kappa]\ge0
\end{equation}
with $g_\kappa$ from Corollary~\ref{cor:edge2d}. For two triangles this is \eqref{eq:cotcrit}. The condition also covers meshes that contain both triangles and rectangles. Lemma~\ref{positive} and its proof also hold for parallelograms, with the affine reflection that exchanges $i$ with $k$ and $j$ with $l$, but there the pairs of opposite corners have to be checked separately with \eqref{eq:thales}.

For rectangles the obtuse angles are easy to locate. By Thales' theorem, $\alpha(Z)$ is obtuse exactly if $Z$ lies in the open half-disc over the edge $ij$. The circumcircle of the rectangle has the diameter $jk$, so the second product in \eqref{eq:thales} is nonpositive on the whole cell. \emph{Pairs of opposite corners thus never cause a positive entry.}

We use the following notation for a rectangle with sides $H_1\ge H_2$ and aspect ratio $\rho=H_1/H_2\ge1$. Let $(x,y)\in[0,1]^2$ be reference coordinates with $x$ along the long side. For the two nodes on the lower long side, the gradient product times the area Jacobian is
\begin{equation}\label{G}
 G_\rho(x,y):=H_1H_2\grad\phi_i\cdot\grad\phi_j=\rho\,x(1-x)-\frac{(1-y)^2}{\rho}.
\end{equation}
For the vertical pair, replace $\rho$ by $1/\rho$ and exchange $x$ and $y$. Direct integration and, for $\rho\le2$, polar coordinates $r,\varphi$ around the midpoint of $ij$, where $-(i-Z)\cdot(j-Z)=\frac14H_1^2-r^2$, give
\begin{equation}\label{posint}
\int_{[0,1]^2}G_\rho=\frac{\rho}{6}-\frac1{3\rho},\qquad
\int_{[0,1]^2}\pos{G_\rho}=\frac1{|K|^2}\int_0^\pi\!\!\int_0^{H_1/2}\Bigl(\frac{H_1^2}4-r^2\Bigr)r\dd r\dd\varphi=\frac{\pi\rho^2}{64}.
\end{equation}

\subsection{The sharp criterion}
The criterion holds for exact integration and for a class of quadrature rules. We call $\Q$ an \emph{admissible rule} if it is exact integration on the reference square, or a quadrature rule with positive weights and interior nodes that is invariant under the symmetries of the square, integrates the constant-coefficient stiffness products exactly (and the mass products if $\beta>0$), and satisfies \eqref{qcoercivity} on the meshes and stars considered. Tensor Gauss rules with $n\ge2$ points per direction are admissible.

\begin{theorem}[Sharp criterion on rectangles]\label{rectangle}
Let $\Q$ be an admissible rule. All local offdiagonal entries are nonpositive for every coefficient with $\mu_0\le b\le\mu_1$ and $0\le r\le\beta$ if and only if
\begin{equation}\label{rectgeneral}
 \rho^2+6\rho(\kappa-1)\,\Q(\pos{G_\rho})+\frac{\beta H_1^2}{3\mu_0}\le2.
\end{equation}
If every cell satisfies \eqref{rectgeneral}, the DMP holds for every discrete solution. On a family of congruent rectangles that contains the four-rectangle star, \eqref{rectgeneral} is also necessary for the uniform DMP guarantee. For exact integration, \eqref{rectgeneral} reads
\begin{equation}\label{rectexact}
\boxed{\;\rho^2+\frac{3\pi}{32}(\kappa-1)\rho^3+\frac{\beta H_1^2}{3\mu_0}\le2,\;}
\end{equation}
and for squares of side $h$
\begin{equation}\label{square}
\boxed{\;\frac{3\pi}{32}(\kappa-1)+\frac{\beta h^2}{3\mu_0}\le1.\;}
\end{equation}
\end{theorem}
\begin{proof}
By \eqref{scalar}, $S_{\Bset}(p,q)=\mu_0\,p^Tq+(\mu_1-\mu_0)\pos{p^Tq}$. The envelope of the pair on the long side is therefore
\begin{equation}\label{edgeenv}
 E_{\rm long}=\mu_0\left(\frac\rho6-\frac1{3\rho}\right)
 +(\mu_1-\mu_0)\,\Q(\pos{G_\rho})+\frac{\beta H_1H_2}{18},
\end{equation}
and multiplication by $6\rho/\mu_0$ gives \eqref{rectgeneral}. In particular \eqref{rectgeneral} requires $\rho\le\sqrt2$.

The other pairs are less restrictive. For the short side replace $\rho$ by $1/\rho$ and exchange the sides. The function $r\pos{G_r}=\pos{r^2x(1-x)-(1-y)^2}$ is nondecreasing in $r$, so the condition on the short side follows from \eqref{rectgeneral}. For opposite corners the product of the gradients is nonpositive by Lemma~\ref{positive}, and the envelope is $-\frac{\mu_0}6(\rho+\rho^{-1})+\frac{\beta H_1H_2}{36}$. Since \eqref{rectgeneral} implies $\beta H_1H_2\le3\mu_0(2-\rho^2)/\rho\le3\mu_0$, it is at most $-\mu_0/4$.

Theorem~\ref{thm:borderline} gives sufficiency. On the star, the two cells at the central long edge have the same envelope by reflection. If \eqref{rectgeneral} fails, the assembled envelope $2E_{\rm long}$ is positive and Lemma~\ref{star} gives a violation. For exact integration with $\rho\le\sqrt2$, \eqref{posint} turns \eqref{rectgeneral} into \eqref{rectexact}. For $\rho>\sqrt2$ both conditions fail already at $\kappa=1$.
\end{proof}

Without reaction, squares admit the contrast
\[
 \kappa\le1+\frac{32}{3\pi}\approx4.3953 .
\]
With reaction, a suitable mesh size exists exactly when $\kappa$ is smaller than this value. For $\kappa=1$, \eqref{rectexact} recovers the condition $\rho\le\sqrt2$ of~\cite{CH84} and the size restriction of~\cite{BKK25}.

It is instructive to compare this with separate estimates. If one bounds the positive transverse part with $b=\mu_1$ and the negative part with $b=\mu_0$, the entry on a square is at most $\mu_1/6-\mu_0/3$, which gives only $\kappa\le2$. This estimate allows two different values of $b$ at the same point. Maximizing the sum with one common value gains a factor of more than two (Figure~\ref{fig:geometry}(b)).

\subsection{The threshold depends on the quadrature rule}\label{sec:quadthr}
For pure diffusion on squares, \eqref{rectgeneral} becomes $\kappa\le\kappa_\circ$ with the \emph{entry threshold}
\begin{equation}\label{eq:kappacirc}
 \kappa_\circ=\kappa_\circ(\Q)=1+\frac1{6m_+},\qquad m_+=\Q(\pos{G_1}).
\end{equation}
The threshold is large if the rule sees little of the positive part of $G_1$.

\begin{corollary}[$2\times2$ Gauss rule]\label{gauss2}
For the $2\times2$ Gauss rule, all local offdiagonal entries are nonpositive for every admissible coefficient if and only if
\begin{equation}\label{rectgauss}
\rho^2+\frac{\kappa-1}{2}\big(\rho^2-2+\sqrt3\big)+\frac{\beta H_1^2}{3\mu_0}\le2 .
\end{equation}
On squares this is $\frac{\sqrt3-1}{2}(\kappa-1)+\beta h^2/(3\mu_0)\le1$, and $\kappa_\circ=2+\sqrt3\approx3.732$.
\end{corollary}
\begin{proof}
The nodes are $(x_\pm,y_\pm)$ with $x_\pm=y_\pm=\frac12\pm\frac1{2\sqrt3}$ and weight $1/4$. There $x(1-x)=\frac16$ and $(1-y_\pm)^2=\frac13\mp\frac1{2\sqrt3}$, so $G_\rho(x,y_\pm)=(\rho^2-2\pm\sqrt3)/(6\rho)$. For $1\le\rho\le\sqrt2$ exactly the two nodes with $y=y_+$ give positive values, and $\Q(\pos{G_\rho})=(\rho^2-2+\sqrt3)/(12\rho)$. Inserting this into \eqref{rectgeneral} gives \eqref{rectgauss}. For $\rho>\sqrt2$ both conditions fail at $\kappa=1$.
\end{proof}
For the $3\times3$ rule only the nodes with $y=(1+\sqrt{3/5})/2$ contribute, and
\[
 \kappa_\circ=1+\frac{18}{3\sqrt{15}-7}\approx4.897,
\]
which is larger than the value for exact integration. For $n=2,\dots,10$ points per direction the thresholds are $3.732$, $4.897$, $4.205$, $4.538$, $4.401$, $4.454$, $4.371$, $4.413$ and $4.372$. They converge to $1+32/(3\pi)$, since $\pos{G_1}$ is continuous, but not monotonically. The common $2\times2$ rule is thus clearly more restrictive than exact integration.

\subsection{Bounded drift}\label{sec:rectdrift}
\begin{corollary}[Squares with bounded drift]\label{rem:rectdrift}
Consider squares of side $h$ with $|\w|\le\omega$ and exact integration, and put
\[
 c_e=\int_{[0,1]^2}(1-x)(1-y)\sqrt{x^2+(1-y)^2}\dd x\dd y\approx0.195527 .
\]
If
\begin{equation}\label{eq:squaredrift}
 \frac{3\pi}{32}(\kappa-1)+\frac{\beta h^2}{3\mu_0}+6c_e\frac{\omega h}{\mu_0}\le1,\qquad 6c_e\approx1.17316,
\end{equation}
then the DMP holds for every coefficient in the class. The condition is necessary on the four-square star.
\end{corollary}
\begin{proof}
The drift can be chosen independently of $b$ and $r$. By \eqref{envelope} it adds $\omega\int_K\phi_i|\grad\phi_j|$ to the envelope. This is $c_e\omega h$ for an edge pair and $c_d\omega h$ for opposite corners, where $c_d=\int(1-x)(1-y)\sqrt{x^2+y^2}$. Multiplying the edge envelope by $6/\mu_0$ gives \eqref{eq:squaredrift}. Replacing $y$ by $1-y$ in $c_e$ and pairing $y$ with $1-y$, we obtain
\[
 c_e-c_d=\int_0^1\!\!\int_{1/2}^1(1-x)(2y-1)\Bigl(\sqrt{x^2+y^2}-\sqrt{x^2+(1-y)^2}\Bigr)\dd y\dd x>0 .
\]
Hence \eqref{eq:squaredrift} also makes the opposite-corner envelope $-\frac{\mu_0}3+\frac{\beta h^2}{36}+c_d\omega h$ negative. Theorem~\ref{thm:borderline} and Lemma~\ref{star} complete the proof.
\end{proof}
The contrast term does not depend on $h$, while the reaction and drift terms scale like $h^2$ and $h$. If $\frac{3\pi}{32}(\kappa-1)<1$, refinement therefore removes the restrictions caused by drift and reaction but not the contrast restriction. For constant diffusion without reaction, \eqref{eq:squaredrift} bounds the cell P\'eclet number $\omega h/(2\mu_0)$ by $1/(12c_e)\approx0.426$.

\subsection{Beyond the entry threshold on larger meshes}\label{sec:fixed}
On the four-square star, contrasts above $\kappa_\circ$ lead to violations. On larger meshes the path criterion of Subsection~\ref{sec:paths} guarantees a strictly larger contrast, for every coefficient and uniformly under refinement. We consider pure diffusion with full Dirichlet boundary and normalize $\mu_0=1$.

\begin{figure}[!htbp]
\centering
\includegraphics[width=300.76bp]{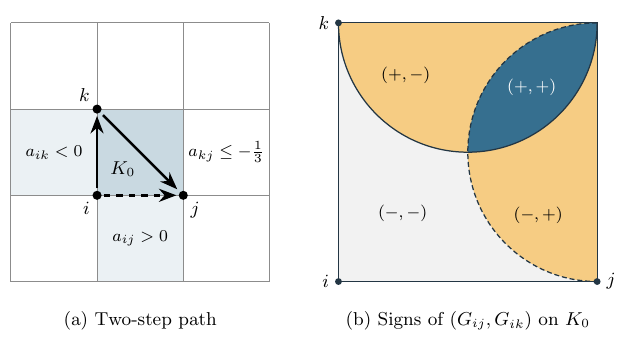}
\caption{(a) The path $i\to k\to j$ compensates for the positive entry $a_{ij}$. The pairs $ij$ and $ik$ share $K_0$, and each has one further contributing square (light). (b) The solid and dashed arcs mark $G_{ij}=0$ and $G_{ik}=0$. The pair of signs refers to $(G_{ij},G_{ik})$. On the regions $(+,-)$ and $(-,+)$ a common coefficient cannot be favourable for both entries.}\label{fig:paths}
\end{figure}

\paragraph{The mechanism} Let $i$ and $j$ be horizontal neighbours with $a_{ij}>0$, and let $k$ be a vertical neighbour of $i$ such that $i,j,k$ are corners of a common square $K_0$ (Figure~\ref{fig:paths}(a)). To make $a_{ij}$ positive, the coefficient must be large in the half-disc of $K_0$ opposite the edge $ij$. Most of this half-disc is unfavourable for the pair $ik$ (Figure~\ref{fig:paths}(b)), so that $a_{ik}$ becomes clearly negative. The nodes $k$ and $j$ are opposite corners and always have a negative entry. If $k$ is a free node, the path $i\to k\to j$ compensates for $a_{ij}$. Its first step is an edge and its second step a diagonal. No pair of nodes is therefore used in both roles, and the path condition \eqref{eq:pathcond} holds with the factor one.

\paragraph{Assumption on the mesh} Consider a conforming mesh of congruent axis-parallel squares on a connected Lipschitz polygon. With full Dirichlet boundary, every free vertex is interior and belongs to four squares. We assume that
\begin{equation}\label{eq:freeneigh}
 \text{every free vertex has a free horizontal neighbour and a free vertical neighbour.}
\end{equation}
An $N_x\times N_y$ grid with $N_x,N_y\ge2$ satisfies \eqref{eq:freeneigh} if and only if $N_x,N_y\ge3$. The assumption also covers L-shaped domains and other unions of squares whose arms are at least three cells wide.

\begin{theorem}[The DMP beyond the entry threshold]\label{thm:fixed}
Consider pure scalar diffusion with values in $[1,\kappa]$ on a square mesh with full Dirichlet boundary.
\begin{enumerate}[label=(\alph*),leftmargin=*]
\item If the mesh satisfies \eqref{eq:freeneigh}, the DMP holds for every coefficient, for $\kappa\le4.69$ under exact integration (computer-assisted beyond $4.6$) and for $\kappa\le4.04$ with the $2\times2$ Gauss rule.
\item There is a number $\delta_0>0$, independent of the mesh and of the number $n\ge2$ of Gauss points, such that under \eqref{eq:freeneigh} the DMP holds for $\kappa\le\kappa_\circ+\delta_0$ under exact integration and for all tensor Gauss rules.
\item Assumption \eqref{eq:freeneigh} cannot be dropped. On every $N_x\times2$ grid with $N_x\ge2$, the DMP holds for all coefficients if and only if $\kappa\le\kappa_\circ$.
\end{enumerate}
\end{theorem}
\begin{proof}
Let $\Q$ be exact integration on the reference square or a tensor Gauss rule with $n\ge2$ points per direction. For a Gauss rule only the values of the coefficient at its nodes matter.

\emph{Step 1: reduction to one path.} Entries of opposite corners are at most $-\frac13$, so a positive entry in a free row belongs to an edge $ij$. By \eqref{eq:freeneigh}, $i$ has a free neighbour $k$ perpendicular to $ij$. Since $i$ is interior, $i,j,k$ are corners of a mesh square, even if $j$ is a Dirichlet node. We assign $k$ to the pair $(i,j)$. First steps are edges and second steps are diagonals, so $n_{ik}=n_{kj}=1$. For constant coefficients there are no positive entries. By Lemma~\ref{lem:path} the DMP holds for all coefficients with values in $[1,\kappa]$ if
\begin{equation}\label{eq:kappa2}
 a_{ij}\,a_{kk}\le a_{ik}\,a_{kj}\qquad\text{whenever }a_{ij}>0 .
\end{equation}
The required signs then hold, because $a_{kj}\le-\frac13$. The four entries involve five squares, namely $K_0$, the other square at the edge $ij$, and the three other squares at $k$. They do not depend on the mesh size. Coefficients with a smaller contrast belong to the same class, so it suffices to consider the largest $\kappa$ in each statement.

\emph{Step 2: envelopes.} For the corners $i=(0,0)$, $j=(1,0)$ and $k=(0,1)$ of the reference square let $G_{rs}=\grad\phi_r\cdot\grad\phi_s$. We need the products
\[
\begin{aligned}
 G_{ij}&=x(1-x)-(1-y)^2, &\qquad G_{kj}&=-x(1-x)-y(1-y),\\
 G_{ik}&=y(1-y)-(1-x)^2, & G_{kk}&=(1-x)^2+y^2 .
\end{aligned}
\]
Their integrals are $-\frac16$, $-\frac13$, $-\frac16$ and $\frac23$, and $\Q$ reproduces them exactly. The largest value of $\Q(bg)$ for $1\le b\le\kappa$ is $\Sigma_\kappa(g):=\Q(g)+(\kappa-1)\Q(\pos g)$. By symmetry $\Sigma_\kappa(G_{ij})=\Sigma_\kappa(G_{ik})=m_+(\kappa-\kappa_\circ)$. We apply Lemma~\ref{pathenvelope} with $P=i$, $Q=j$, $R=k$. Summing over the squares that contribute to each entry, we obtain
\begin{equation}\label{eq:condI}
\begin{aligned}
 \mathcal E(\phi_k,\phi_j+\theta\phi_k)&=\Sigma_\kappa(G_{kj}+\theta G_{kk})+2\kappa\theta,\\
 \mathcal E(\phi_i,\phi_j+\theta\phi_k)&=\Sigma_\kappa(G_{ij}+\theta G_{ik})+(1+\theta)\,m_+(\kappa-\kappa_\circ),\\
 \mathcal E(\phi_i+\nu\phi_k,\phi_j+\theta\phi_k)&=\Sigma_\kappa\bigl(G_{ij}+\theta G_{ik}+\nu(G_{kj}+\theta G_{kk})\bigr)+m_+(\kappa-\kappa_\circ)\\
 &\quad+\theta\,\Sigma_\kappa(G_{ik}+\nu G_{kk})+\tfrac43\kappa\nu\theta .
\end{aligned}
\end{equation}

\emph{Step 3: part (b).} Let $\theta_0=\theta_1=\theta:=1/(8\kappa)$. Since $G_{kj}\le0\le G_{kk}$, the first line is at most $-\frac13+\frac23\theta+(\kappa-1)\frac23\theta+2\kappa\theta=0$. The second line is
\[
 (1+\theta)\Bigl(-\frac16+m_+(\kappa-\kappa_\circ)\Bigr)+(\kappa-1)\,\Q(\pos{G_{ij}+\theta G_{ik}}) .
\]
Every Gauss rule with $n\ge2$ has a node $a\in(0,\frac12)$, and at $(a,1-a)$ we have $G_{ij}=a(1-2a)>0>-(1-a)(1-2a)=G_{ik}$. Hence $\Q(\pos{G_{ij}+\theta G_{ik}})<(1+\theta)m_+$, and the same holds for exact integration. At $\kappa=\kappa_\circ=1+1/(6m_+)$ the second line is therefore negative, and by continuity it remains so up to some $\kappa>\kappa_\circ$. As $n\to\infty$, all terms converge to their values for exact integration, locally uniformly in $\kappa$. The gain is thus bounded below for all large $n$, and only finitely many rules remain. This gives $\delta_0$.

\emph{Step 4: the $2\times2$ Gauss rule.} At its nodes $G_{ij}$ takes the values $q_-$ (for $y>\frac12$) and $-q_+$ (for $y<\frac12$) with $q_\pm=(\sqrt3\pm1)/6$, and $G_{ik}$ takes the same values according to $x$. Moreover, $G_{kj}=-\frac13$ at all nodes, and $G_{kk}$ lies between $\frac23-\frac1{\sqrt3}$ and $\frac23+\frac1{\sqrt3}$. Let $b^*$ be the coefficient with the value $\kappa$ at the nodes of the two squares at the edge $ij$ where $G_{ij}>0$, at the nodes of the other square at the edge $ik$ where $G_{ik}>0$, and in the two remaining squares at $k$, and the value $1$ elsewhere. With $z=\kappa q_--q_+$ its entries are
\[
 a_{ij}^*=z,\qquad a_{ik}^*=\frac z2-\frac{\kappa+1}{12},\qquad a_{kj}^*=-\frac{\kappa+1}6,\qquad a_{kk}^*=2\kappa+\frac23 .
\]
Its condensed entry is
\[
 a_{ij}^*-\frac{a_{ik}^*a_{kj}^*}{a_{kk}^*}=\frac{(25\sqrt3-26)\kappa^2-(36+16\sqrt3)\kappa-(10+9\sqrt3)}{72\,a_{kk}^*} .
\]
For $\kappa\ge1$ the numerator changes its sign only at $\kappa_{\rm G}:=\bigl(18+8\sqrt3+(931+304\sqrt3)^{1/2}\bigr)/(25\sqrt3-26)\approx4.0479$. We show that \eqref{eq:kappa2} holds up to this contrast. Let $\kappa=\kappa_{\rm G}$, and put $\nu=-a_{ik}^*/a_{kk}^*$, $\theta_0=1/(6\kappa+2)$ and $\theta_1=\frac15$. Then $0<\nu<0.046$, and the values at the nodes show that $b^*$ maximizes $a(\phi_i+\nu\phi_k,\phi_j+\theta\phi_k)$ for all $\theta\in[0,\frac15]$. By the choice of $\nu$ the maximum does not depend on $\theta$ and equals the condensed entry of $b^*$, which is zero. This gives the two conditions on the right of \eqref{eq:pathenvelope}. For the conditions on the left, $G_{kj}+\theta_0G_{kk}<0$ at all nodes, so $\mathcal E(\phi_k,\phi_j+\theta_0\phi_k)=-\frac13+\frac23\theta_0+2\kappa\theta_0=0$, and $\mathcal E(\phi_i,\phi_j+\frac15\phi_k)<-0.04$ by \eqref{eq:condI}.

\emph{Step 5: exact integration.} For $\kappa=4.69$ the numbers $\theta_0=0.033$, $\theta_1=0.1$ and $\nu=0.035$ satisfy \eqref{eq:pathenvelope}. The functions in \eqref{eq:condI} are quadratic polynomials. The supplement divides the reference square into $900\times900$ subcells. It integrates a positive part exactly on subcells where the function is nonnegative, and uses an upper bound of the maximum where the sign may change. In exact arithmetic the resulting upper bounds are about $-1.6\cdot10^{-3}$ and $-5.2\cdot10^{-4}$ for the first row of \eqref{eq:pathenvelope}, and $-5.3\cdot10^{-3}$ and $-2.3\cdot10^{-4}$ for the second row. \ref{app:hand} contains a proof for $\kappa=4.6$ that does not need a computer.

\emph{Step 6: part (c).} For $\kappa\le\kappa_\circ$ the DMP follows from Theorem~\ref{rectangle}. Let $\kappa>\kappa_\circ$ and consider the Dirichlet vertex $Q=(0,1)$ and the free vertex $P=(1,1)$ in grid indices. By Theorem~\ref{exact} or Proposition~\ref{quad} there is a coefficient with $a_{PQ}>0$. On an $N_x\times2$ grid, $P$ is the only free vertex that shares a square with $Q$. For zero load and the boundary datum $-\phi_Q$, the free part of the solution is $\mathbf A^{-1}\tilde{\mathbf A}e_Q=a_{PQ}\mathbf A^{-1}e_P$, and its value at $P$ is positive because $\mathbf A$ is symmetric positive definite.
\end{proof}

\begin{remark}[Limit of the method]\label{rem:limit}
The inequality \eqref{eq:kappa2} for a single path cannot give much more. For the $2\times2$ Gauss rule it holds for all coefficients if and only if $\kappa\le\kappa_{\rm G}\approx4.0479$. Sufficiency is Step~4, and for $\kappa>\kappa_{\rm G}$ the coefficient $b^*$ violates it. For exact integration the limit is about $4.696$ (a numerical estimate), and the supplement contains a coefficient that violates \eqref{eq:kappa2} at $\kappa=4.70$. By Lemma~\ref{doublestar} with $P=i$, $Q=j$ and $R=k$, these coefficients violate the DMP on the grid with two columns and three rows. There the DMP already fails for $\kappa>\kappa_\circ$ by Theorem~\ref{thm:fixed}(c), so this is a limit of \eqref{eq:kappa2} and not of the DMP under \eqref{eq:freeneigh}. Contrasts beyond these limits require more information than \eqref{eq:kappa2}.
\end{remark}

The next result bounds the attainable contrast from above. A single violation on one grid suffices.

\begin{proposition}[Upper bounds]\label{prop:upper}
On the $3\times3$ grid there are coefficients with values in $[1,\kappa]$ that violate the DMP for $\kappa=4.82$ under exact integration and for $\kappa=4.19$ with the $2\times2$ Gauss rule. Hence the largest contrast that guarantees the DMP on all square meshes satisfying \eqref{eq:freeneigh} lies in $[4.69,4.82)$ and $[4.04,4.19)$, respectively.
\end{proposition}
\begin{proof}
Take $P=(1/3,1/3)$, $Q=(1/3,0)$ and the two-valued coefficients in the supplement. They are constant on $32\times32$ subcells per square, or given at the Gauss nodes. By Cramer's rule, the response at $P$ to the boundary datum $\phi_Q$ is $\det \mathbf A_P/\det\mathbf A$, where $\mathbf A_P$ is $\mathbf A$ with the column of $P$ replaced by $-\tilde{\mathbf A}e_Q$. Exact arithmetic in $\mathbb Q$ and $\mathbb Q(\sqrt3)$ gives $\det\mathbf A>0>\det\mathbf A_P$. The responses are approximately $-4.5\cdot10^{-5}$ and $-1.7\cdot10^{-4}$. The datum $-\phi_Q$ thus gives a positive value at $P$. A largest contrast exists, because the solutions for the truncated coefficients $\min\{b,\kappa^\prime\}$ converge as $\kappa^\prime\uparrow\kappa$.
\end{proof}

Bouchon~\cite{Bou07} shows that a diagonally dominant M-matrix remains inverse-positive under small positive perturbations. His bound involves the ratios $a_{ii}/|a_{ij}|$ over the nonzero offdiagonal entries. They are unbounded here, since entries can be arbitrarily close to zero. The common coefficient on $K_0$ takes their place. For fixed operators see also~\cite{DDS05,DS25,Vej12}.

\section{Triangular prisms: the best height}\label{sec:prism}
We now consider right prisms $K=T\times[0,H]$ over an acute triangle $T$ with the six-node element $P_1(T)\otimes P_1([0,H])$. Two pairs of nodes compete. If the prism is flat, vertical derivatives dominate, and pairs in the same horizontal layer can get a positive entry. If the prism is tall, horizontal derivatives dominate, and vertical pairs can get a positive entry. An admissible height must avoid both, and for variable diffusion there is a best height. We use exact integration and scalar diffusion with $\mu_0\le b\le\mu_1$, reaction $0\le r\le\beta$, no drift and no Robin term.

\subsection{Envelopes and the local criterion}
Let $\lambda_1,\lambda_2,\lambda_3$ be the barycentric coordinates of $T$. For distinct base vertices $i,j$ let $\alpha_{ij}$ be the base angle opposite the edge $ij$, and put
\[
 \varsigma_{ij}=-\grad\lambda_i\cdot\grad\lambda_j=\frac{\cot\alpha_{ij}}{2|T|}>0,\qquad D_i=|\grad\lambda_i|^2,\qquad
 Z=H^{-2},\qquad \gamma_0=\frac\beta{\mu_0}.
\]
Thus $D_i^{-1/2}$ is the height of $T$ from vertex $i$, and small $Z$ means a tall prism. There are three types of pairs (Figure~\ref{fig:patches}(b)). \emph{Horizontal} pairs lie in the same layer, \emph{vertical} pairs share the base vertex, and \emph{cross-layer} pairs differ in both.

\begin{figure}[!htbp]
\centering
\includegraphics[width=389.25bp]{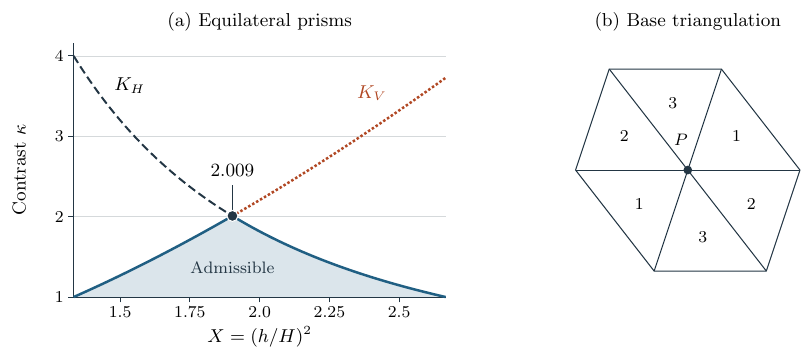}
\caption{(a) Pure diffusion on equilateral prisms with exact integration. A flat prism violates the horizontal bound $K_H$ and a tall prism violates the vertical bound $K_V$. The admissible region is shaded, and the best height is at the crossing. (b) Triangles around a vertex of a lattice mesh. In Corollary~\ref{cor:lattice}, $P$ occupies each of the three base-vertex positions twice.}\label{fig:prismheight}
\end{figure}

\begin{proposition}[Prism envelopes]\label{prismexact}
Let $Z\le4\varsigma_{ij}$ for all $i\ne j$ and $4Z\ge D_i$ for all $i$. Divided by $\mu_0|T|H$, the envelopes are
\begin{align}
 \text{horizontal:}\quad&-\frac{\varsigma_{ij}}3+\frac Z{12}+\frac{\gamma_0}{36}+(\kappa-1)U_{ij},
 & U_{ij}&=\frac{\pi Z^{3/2}}{160\sqrt{\varsigma_{ij}}},\label{prism-normal-h}\\
 \text{vertical:}\quad&\phantom{-}\frac{D_i}6-\frac Z6+\frac{\gamma_0}{36}+(\kappa-1)V_i,
 & V_i&=\frac{D_i}{3}\left(\frac{3\pi\ell_i}{16}-\frac{\ell_i^2}{5}\right),\quad \ell_i=\frac{\sqrt{D_i}}{2\sqrt Z},\label{prism-normal-v}\\
 \text{cross-layer:}\quad&-\frac{\varsigma_{ij}}6-\frac Z{12}+\frac{\gamma_0}{72}.\label{prism-normal-c}
\end{align}
At $\kappa=1$ these formulas hold for all $Z>0$. The correction $U_{ij}$ increases and $V_i$ decreases with $Z$.
\end{proposition}
The proof is a direct integration and is given in \ref{app:prism}. The horizontal envelope requires that $Z$ is not too large, and the vertical envelope requires that $Z$ is not too small. This gives the following picture (Figure~\ref{fig:prismheight}(a)).

\begin{theorem}[Local criterion for prisms]\label{thm:generalprism}
Let the base $T$ be acute, and put
\[
 Z_- =\max_i D_i+\frac{\gamma_0}6,\qquad Z_+=4\min_{i<j}\varsigma_{ij}-\frac{\gamma_0}3 .
\]
All local envelopes are nonpositive if and only if $Z_-\le Z\le Z_+$ and $\kappa\le\min\{K_H(Z),K_V(Z)\}$, where
\[
 K_H(Z)=\min_{i<j}\left\{1+\frac{\varsigma_{ij}/3-Z/12-\gamma_0/36}{U_{ij}}\right\},\qquad
 K_V(Z)=\min_i\left\{1+\frac{Z/6-D_i/6-\gamma_0/36}{V_i}\right\}.
\]
These conditions imply the DMP. If $Z_-<Z_+$, the largest contrast is attained at the unique solution of $K_H(Z)=K_V(Z)$. If $Z_-=Z_+$, only $\kappa=1$ is possible. If $Z_->Z_+$, or if the base is not acute, no height is admissible.
\end{theorem}
\begin{proof}
At $\kappa=1$, nonpositivity of the horizontal and vertical envelopes means $Z\le Z_+$ and $Z\ge Z_-$. The terms with $\kappa-1$ are nonnegative, so these conditions are necessary for every $\kappa$. For $Z_-\le Z\le Z_+$, Proposition~\ref{prismexact} applies, since $Z\le4\varsigma_{ij}$ and $Z\ge D_i$. The cross-layer envelope is then negative, because $\gamma_0/72\le\varsigma_{ij}/6-Z/24$. Solving the two other inequalities for $\kappa$ gives $K_H$ and $K_V$. On a nondegenerate interval, $K_H$ decreases strictly to $K_H(Z_+)=1$ and $K_V$ increases strictly from $K_V(Z_-)=1$, so the minimum is largest at the crossing. Theorem~\ref{thm:borderline} gives the DMP. If the base is not acute, some $\varsigma_{ij}\le0$, and the horizontal envelope is positive already at $\kappa=1$.
\end{proof}

\begin{corollary}[Equilateral base]\label{opt}
Let the base be equilateral with side $h$, and put $X=(h/H)^2$ and $\bt=\beta h^2/\mu_0$. A height that is admissible for some $\kappa\ge1$ exists if and only if $\bt\le8/3$, and then $X\in[\frac43+\frac{\bt}6,\frac83-\frac{\bt}3]$. Without reaction, the best height and the corresponding contrast are
\[
 \frac Hh\approx0.725,\qquad \kappa\approx2.009 .
\]
For $\bt=1$ the largest contrast is $\kappa\approx1.639$ at $H/h\approx0.7325$. On families of congruent prisms that contain the twelve-prism star, these values are sharp for the uniform DMP.
\end{corollary}
\begin{proof}
Here $h^2\varsigma_{ij}=2/3$ and $h^2D_i=4/3$, and Theorem~\ref{thm:generalprism} gives the interval. The crossing is at $X\approx1.902516$ for $\bt=0$ and at $X\approx1.863796$ for $\bt=1$. Around a vertical edge of the twelve-prism star, all six envelopes are equal, and so are the four envelopes around a horizontal edge. Lemma~\ref{star} gives sharpness.
\end{proof}
Estimating the horizontal and vertical derivatives separately, as in~\cite[Theorem~4.4]{BKK25}, would allow only $\kappa\le\sqrt2$ for $\bt=0$.

\subsection{Assembly improves the best height}
For a base that is not equilateral, the local vertical condition is determined by the shortest height of the base triangle. In a mesh, however, several prisms with different base angles meet at a vertical edge. Their contributions are added, and only the mean of the $D_i$ matters.

\begin{corollary}[Assembled optimum on lattice meshes]\label{cor:lattice}
Tile the plane by translates of an acute triangle $T$ and of its point reflection, and extrude this tiling in layers of height $H$. Consider all finite connected Lipschitz submeshes with full Dirichlet boundary and at least one interior vertex. Put
\[
 Z_a=\frac13\sum_i D_i+\frac{\gamma_0}6,\qquad K_a(Z)=1+\frac{Z-Z_a}{2\sum_iV_i}.
\]
This family has the uniform DMP guarantee exactly when $Z_a\le Z\le Z_+$ and $\kappa\le\min\{K_H(Z),K_a(Z)\}$. If $Z_a<Z_+$, the best height is given by the unique solution of $K_H=K_a$. If the base is not equilateral, the largest contrast exceeds the local one of Theorem~\ref{thm:generalprism} whenever the latter exists.
\end{corollary}
\begin{proof}
Let $T$ have the vertices $0,e,f$. The tiling consists of the lattice translates of $T$ and $T'=e+f-T$. The six triangles at the vertex $0$ are $T$, $T-e$, $T-f$, $T'-e-f$, $T'-f$ and $T'-e$. In the first three, the vertex $0$ takes the positions of $0$, $e$ and $f$ in $T$, and the same holds for the last three. Every vertex therefore occupies each of the three base-vertex positions twice (Figure~\ref{fig:prismheight}(b)).

A vertical edge from a free vertex lies in the six prisms above or below these triangles, so its assembled envelope is twice the sum of the three local vertical envelopes. By \eqref{prism-normal-v}, divided by $2\mu_0|T|H$, it equals
\[
 \sum_i\Bigl(\frac{D_i-Z}6+\frac{\gamma_0}{36}\Bigr)+(\kappa-1)\sum_iV_i
 =\frac{Z_a-Z}2+(\kappa-1)\sum_iV_i .
\]
This formula applies for $Z\ge Z_a$, since then $4Z\ge\frac43\sum_jD_j\ge D_i$. It is nonpositive exactly for $Z\ge Z_a$ and $\kappa\le K_a(Z)$. A horizontal edge lies in two triangles with the same opposite angle and hence in four prisms with equal envelopes, which gives $Z\le Z_+$ and $\kappa\le K_H(Z)$. Cross-layer envelopes are negative as before. Theorem~\ref{thm:borderline} gives sufficiency and Lemma~\ref{star} necessity. Since $K_a$ increases and $K_H$ decreases strictly, the best height is at their crossing.

It remains to compare $K_a$ with $K_V$ for $Z_-\le Z\le Z_+$. Write $K_{V,i}=1+N_i/V_i$ with $N_i=\frac{Z-D_i}6-\frac{\gamma_0}{36}\ge0$. Then $K_a=\sum_iV_iK_{V,i}/\sum_iV_i$ is a weighted mean of the numbers $K_{V,i}$, whereas $K_V$ is their minimum. For fixed $Z$, $N_i$ decreases and $V_i$ increases strictly with $D_i$. If the base is not equilateral, the $D_i$ are not all equal, hence $K_a>K_V$. If $Z_-<Z_+$, the crossing of $K_H$ and $K_a$ thus lies to the left of the local crossing and has a larger value. If $Z_-=Z_+$, the local optimum is $\kappa=1$, while $Z_a<Z_-=Z_+$ gives an interval on which both bounds exceed one.
\end{proof}

\begin{example}[Assembly can be essential]\label{ex:skew}
Consider the isosceles base with angles $40^\circ,70^\circ,70^\circ$ and equal sides of length one, and let $\mu_0=1$, $\beta=0$. Here $Z_-\approx2.420>Z_+\approx2.265$. No height gives nonpositive local entries, even for constant diffusion. The assembled interval is not empty. It allows $0.665\le H\le0.708$, and the largest contrast, $1.140$ rounded down, is attained at $H\approx0.6855$.
\end{example}

\section{Coefficients with spatial structure}\label{sec:beyond}
The extremal coefficient in Section~\ref{sec:rect} jumps along a curved line inside every cell. In applications one often knows more about the coefficient. In this section we consider two such cases on squares, namely a single straight interface per cell and a Lipschitz bound. The values of $b$ at different points are then coupled, and the pointwise maximization of Section~\ref{sec:matrix} no longer gives the largest entry. We have to maximize the whole integral. Throughout, $(x,y)\in[0,1]^2$ are reference coordinates on a cell, integration is exact, $\w=0$, $z=0$, and
\[
 G=G_1=x(1-x)-(1-y)^2
\]
is the gradient product for the two vertices on the lower edge of the reference square.

\subsection{Straight material interfaces}\label{sec:straight}
\begin{figure}[!htbp]
\centering
\includegraphics[width=421.08bp]{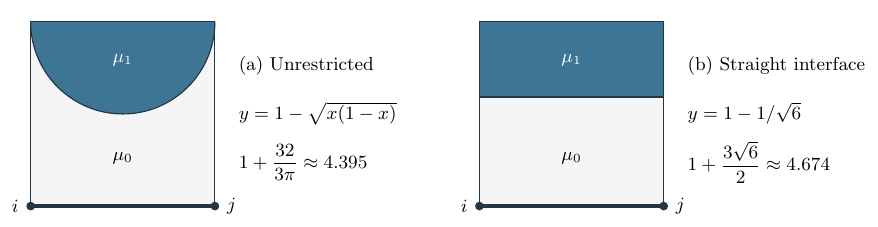}
\caption{Coefficients that maximize the entry for the lower edge $ij$ of a square, with the resulting entry thresholds for pure diffusion. (a) Without restriction, the larger value $\mu_1$ occupies the half-disc $\{G>0\}$. (b) Among coefficients with a straight interface, the worst interface is parallel to the edge.}\label{fig:cut-comparison}
\end{figure}

Suppose that $b$ takes one constant value in $[\mu_0,\mu_1]$ on each side of a straight line through the cell. The line and the two values may differ from cell to cell, and the line may miss the cell. Figure~\ref{fig:cut-comparison} compares the worst coefficient of this kind with the unrestricted one.

\begin{proposition}[Straight interfaces]\label{prop:straight}
For every closed half-plane $\Pi$,
\begin{equation}\label{eq:halfplane}
 \int_{\Pi\cap[0,1]^2}G\le\frac1{9\sqrt6},
\end{equation}
with equality for $\Pi=\{y\ge1-1/\sqrt6\}$. Consequently, on congruent squares of side $h$ with at most one straight interface per cell and $0\le r\le\beta$, all local offdiagonal entries are nonpositive if and only if
\begin{equation}\label{eq:straight}
 \frac{\sqrt6}{9}(\kappa-1)+\frac{\beta h^2}{3\mu_0}\le1 .
\end{equation}
The DMP then holds. If \eqref{eq:straight} fails, a coefficient of this class violates the DMP on the four-square star. For $\beta=0$ the threshold is $\kappa=1+3\sqrt6/2\approx4.674$.
\end{proposition}
\begin{proof}
Inequality \eqref{eq:halfplane} is proved in \ref{app:straight}. If $b$ has the values $b^-\le b^+$ on the two sides, then $\int bG=b^-\int G+(b^+-b^-)\int_{\Pi\cap[0,1]^2}G$ for a half-plane $\Pi$. Since $\int G=-1/6$, the largest local edge entry is
\[
 -\frac{\mu_0}6+\frac{\mu_1-\mu_0}{9\sqrt6}+\frac{\beta h^2}{18},
\]
and multiplication by $6/\mu_0$ gives \eqref{eq:straight}. Entries of opposite corners are negative as in the proof of Theorem~\ref{rectangle}, and Lemma~\ref{lem:matrix} gives the DMP. For necessity consider the star $[-h,h]^2$ with centre $P$, and let $r=\beta$, $b=\mu_1$ for $|y|>(1-1/\sqrt6)h$ and $b=\mu_0$ otherwise. Each cell has one straight interface, and both cells at the edge from $P$ to $Q=(h,0)$ attain equality in \eqref{eq:halfplane}. Hence $a_{PQ}>0$ if \eqref{eq:straight} fails, and the star equation gives a violation as in Lemma~\ref{star}.
\end{proof}
The worst interface is parallel to the edge. Additional parallel layers do not lower the threshold. Indeed, for a coefficient that depends on $y$ only, the entry involves $\int_0^1G\dd x=\frac16-(1-y)^2$, and the positive part of this function has the integral $1/(9\sqrt6)$. Arbitrary coefficients that depend on $y$ only thus have the same threshold as a single interface. The supplementary note contains an example with a layered material. It shows that a coarse quadrature rule can hide a violation or cause one, depending on the position of its nodes.

\subsection{Lipschitz coefficients}\label{sec:regular}
If $b$ is constant on a cell, its edge entry is negative regardless of jumps between cells. More generally, only the variation of $b$ within a cell matters. Applying \eqref{square} on each cell with the local bounds of $b$ gives the sufficient condition
\begin{equation}\label{lip-simple}
 \frac{3\pi}{32}\,\osc_K b+\frac{\beta h^2}3\le\inf_Kb\qquad\text{for all cells }K,
\end{equation}
where $\osc_Kb=\sup_Kb-\inf_Kb$. If $b$ has the Lipschitz constant $L$, then $\osc_Kb\le\sqrt2Lh$, and \eqref{lip-simple} holds on all sufficiently fine meshes, regardless of the global contrast. We now determine the exact dependence on $Lh$.

On a square of side $h$, the coefficient in reference coordinates has the Lipschitz constant $M=Lh$. The largest diffusion entry is
\begin{equation}\label{eq:SMdef}
 S_M=\max\Bigl\{\int_{[0,1]^2}bG:\ \mu_0\le b\le\mu_1,\ \Lip(b)\le M\Bigr\}.
\end{equation}
The maximum exists by the Arzel\`a--Ascoli theorem.

\begin{theorem}[Sharp criterion for Lipschitz coefficients]\label{lipsharp}
Consider meshes of congruent squares of side $h$ and all scalar coefficients with $\mu_0\le b\le\mu_1$, $\Lip(b)\le L$ and $0\le r\le\beta$. If
\begin{equation}\label{lipcrit}
 S_{Lh}+\frac{\beta h^2}{18}\le0,
\end{equation}
then the DMP holds. The condition is necessary on the four-square star, even for smooth coefficients with the same bounds.
\end{theorem}
\begin{proof}
\emph{Sufficiency.} In reference coordinates the coefficient on each cell is admissible in \eqref{eq:SMdef} with $M=Lh$. The symmetries of the square map the other three edges to the lower one and preserve the class. Every local edge entry is therefore at most the left-hand side of \eqref{lipcrit}. The constant field $b=\mu_0$ is admissible and $\int G=-\frac16$, so $S_{Lh}\ge-\mu_0/6$. Hence \eqref{lipcrit} implies $\beta h^2\le3\mu_0$, and the entries of opposite corners are at most $-\mu_0/3+\beta h^2/36\le-\mu_0/4$. Lemma~\ref{lem:matrix} gives the DMP.

\emph{Necessity.} Let $b_*$ attain $S_{Lh}$, and consider the star $[-h,h]^2$ with centre $P$ and $Q=(h,0)$. The reflected field $b(x,y)=b_*(|x|/h,|y|/h)$ has the global Lipschitz constant $L$, because $||x|-|x'||\le|x-x'|$. By symmetry both cells at the edge $PQ$ contribute the maximal value, so $a_{PQ}=2(S_{Lh}+\beta h^2/18)$ for $r=\beta$. If this is positive, the star equation gives a violation as in Lemma~\ref{star}. For smooth coefficients, extend the field by $b_*(\min\{1,|x|/h\},\min\{1,|y|/h\})$ and mollify. This preserves the bounds and the Lipschitz constant, and the entry remains positive.
\end{proof}
The sufficiency part uses the Lipschitz bound only within each cell, so $b$ may jump across mesh lines. The reflection in the necessity part shows that requiring a global Lipschitz bound does not help on the star.

For $\mu_1>\mu_0$, $S_M$ is a continuous, strictly increasing and concave function of $M$, with $S_0=-\mu_0/6$ and $S_M\to-\mu_0/6+\pi(\mu_1-\mu_0)/64$ as $M\to\infty$ (supplementary note, Lemma~S1). For very large $Lh$ the criterion thus approaches the contrast condition \eqref{square}. For small $Lh$ the contrast does not matter, as the next result shows.

\begin{proposition}[Contrast-free slope condition]\label{prop:slope}
Let
\[
 c_*=\max\Bigl\{\int_{[0,1]^2}wG:\ w\ge0,\ \Lip(w)\le1\Bigr\}.
\]
Then $\frac1{48}\le c_*\le\frac1{40}$, and for all $M\ge0$
\begin{equation}\label{eq:slope}
 S_M\le-\frac{\mu_0}6+c_*M,\qquad\text{with equality if }\sqrt2M\le\mu_1-\mu_0 .
\end{equation}
Consequently, for every contrast, the DMP holds on square meshes with
\begin{equation}\label{lipanalytic}
 \frac{3Lh}{20}+\frac{\beta h^2}3\le\mu_0 .
\end{equation}
\end{proposition}
\begin{proof}
Write $b=\mu_0+Mw$ in \eqref{eq:SMdef}. Then $w\ge0$ and $\Lip(w)\le1$, which gives the inequality in \eqref{eq:slope}. For a maximizer $w$ of $c_*$ we have $\min w=0$, since subtracting the minimum $m_0$ changes the integral by $+m_0/6$. Hence $w\le\diam([0,1]^2)=\sqrt2$. If $\sqrt2M\le\mu_1-\mu_0$, the field $\mu_0+Mw$ is admissible and gives equality.

For the upper bound on $c_*$ put $t=1-y$ and $a=x(1-x)$. For fixed $x$ let $p(t)=\int_0^t(a-s^2)\dd s=at-t^3/3$, and let $t_a=\sqrt{3a}\le1$ be its positive zero. Beyond $t_a$ we have $G=a-t^2<0$, so this part contributes at most zero. On $[0,t_a]$ we integrate by parts and use $p\ge0$ and $|\partial_tw|\le1$:
\[
 \int_0^1wG\dd t\le\int_0^{t_a}w\,p'\dd t=-\int_0^{t_a}p\,\partial_tw\dd t\le\int_0^{t_a}p\dd t=\frac34a^2 .
\]
Integration in $x$ gives $c_*\le\frac34\int_0^1x^2(1-x)^2\dd x=\frac1{40}$. For the lower bound take $w=\pos{s-t}$ with $0\le s\le1$. Since $\int_0^1a\dd x=\frac16$, this gives $\int wG=(s^2-s^4)/12$, which equals $\frac1{48}$ for $s=1/\sqrt2$. Finally, \eqref{lipanalytic} is $-\frac{\mu_0}6+\frac{Lh}{40}+\frac{\beta h^2}{18}\le0$ multiplied by $6$, and Theorem~\ref{lipsharp} applies.
\end{proof}
A discretized linear program gives $c_*\approx0.022$, so \eqref{lipanalytic} is within about $15\%$ of the best contrast-free condition. For moderate contrasts larger values of $Lh$ are possible. The supplementary note gives certified bounds for them.

As an example take $b(x,y)=1+9\sin^2(2\pi y)$ on the unit square. The contrast is $10$, so the global condition \eqref{square} fails on every mesh. The local conditions \eqref{lip-simple} and \eqref{lipanalytic} certify the DMP for $h\le1/10$ and $h\le1/9$, respectively (supplementary note, Section~S2).

\section{Numerical experiments}\label{sec:numerics}
The experiments address four questions. How large are the admissible contrasts on typical triangular meshes? Do the conditions predict undershoots in nonlinear problems? How close to the true threshold are the bounds for larger square meshes? Is the predicted prism height really the best one?

\paragraph{Test for the DMP} All experiments use full Dirichlet conditions. On a fixed mesh, let $\mathbf A$ and $\tilde{\mathbf A}$ be the free and the free-to-Dirichlet blocks. For pure diffusion with exact load integration, the DMP holds for all $f\le0$ and all $g_h$ if and only if
\begin{equation}\label{eq:dmptest}
 \mathbf A^{-1}\ge0\qquad\text{and}\qquad -\mathbf A^{-1}\tilde{\mathbf A}\ge0\qquad\text{(entrywise)}.
\end{equation}
Sufficiency is Step~3 in the proof of Lemma~\ref{lem:path}. Conversely, sources concentrated near an interior node show that $\mathbf A^{-1}\ge0$ is necessary. The column of $-\mathbf A^{-1}\tilde{\mathbf A}$ that belongs to a Dirichlet node $Q$ is the \emph{response} to the boundary datum $\phi_Q$ with zero load. A negative response is a violation. Tests with homogeneous Dirichlet data alone would miss it. We write $A_*$ for the largest offdiagonal entry among interacting nodes in the free rows. A positive $A_*$ means that the M-matrix criterion fails, but not necessarily the DMP.

\subsection{Contrast on triangular meshes}\label{sec:num-tri}
Table~\ref{tab:simplex} evaluates Corollary~\ref{cor:edge2d} on two structured meshes with $16$ cells per side and on three Delaunay meshes of the L-shaped domain $(0,2)^2\setminus[1,2]^2$. The latter were generated by Triangle~\cite{She96} with requested minimum angles $20^\circ$, $28^\circ$ and $33^\circ$. Up to the contrasts in the columns ``edge'' and ``path'', the edge criterion and Theorem~\ref{thm:tripath}(a) guarantee the DMP. For the path bound, every critical edge is assigned the vertex of its obtuse angle, or the other opposite vertex if this is not possible. The script \texttt{simplicial\_contrast.py} in the supplement finds the bound by bisection and can be used for other triangulations. Above the contrasts in the columns ``fails'', the DMP fails on this mesh for some coefficient of the class. For tensors this bound is the smallest value of $\kappa_{PQ}^{\rm tens}$ over the edges in Theorem~\ref{thm:edge}(iv). For scalars it was found by a search over coefficients that take the values $1$ and $\kappa$ on the triangles.

\begin{table}[!htbp]\centering\small
\caption{Pure diffusion with full Dirichlet boundary. The DMP holds for all coefficients up to the contrasts in the columns ``edge'' (Corollary~\ref{cor:edge2d}) and ``path'' (Theorem~\ref{thm:tripath}), and it fails for some coefficient above the contrasts in the columns ``fails''. The symbol $\infty$ means no restriction.}\label{tab:simplex}\par\smallskip
\renewcommand{\arraystretch}{1.10}
\begin{tabular*}{\linewidth}{@{\extracolsep{\fill}}lrrrrrrrr@{}}
\toprule
& \multicolumn{3}{c}{Mesh geometry} & \multicolumn{3}{c}{Scalar diffusion} & \multicolumn{2}{c@{}}{Tensor diffusion}\\
\cmidrule(lr){2-4}\cmidrule(lr){5-7}\cmidrule(l){8-9}
Mesh & Triangles & Obtuse & Max.\ angle & edge & path & fails & edge & fails\\
\midrule
Equilateral & 512 & $0\%$ & $60.0^\circ$ & $\infty$ & $\infty$ & -- & $3$ & $3$\\
Right isosceles & 512 & $0\%$ & $90.0^\circ$ & $\infty$ & $\infty$ & -- & $1$ & $1$\\
\midrule
Delaunay, $20^\circ$ & 458 & $17\%$ & $139.9^\circ$ & $1.0062$ & $1.398$ & $2.55$ & $1.0008$ & $2.230$\\
Delaunay, $28^\circ$ & 467 & $17\%$ & $116.3^\circ$ & $1.0111$ & $1.826$ & $3.67$ & $1.0041$ & $1.370$\\
Delaunay, $33^\circ$ & 1033 & $15\%$ & $113.5^\circ$ & $1.0040$ & $2.522$ & $2.81$ & $1$ & $2.228$\\
\bottomrule
\end{tabular*}
\par\smallskip
\begin{minipage}{\linewidth}\footnotesize
The angles in the first column are the requested minimum angles. Contrasts in the columns ``edge'' and ``path'' are rounded down and those in the columns ``fails'' are rounded up. The scalar violations come from a floating-point search. All other bounds are evaluated from the angles.
\end{minipage}
\end{table}

On the structured meshes both tensor bounds agree. The tensor criterion is therefore exact on these meshes and not only on stars. The threshold is $3$ for equilateral triangles and $1$ for right isosceles triangles, whose diagonals face two right angles. Scalar coefficients are not restricted on either mesh.

On the Delaunay meshes the edge criterion admits very little contrast. A few nearly cocircular edges are responsible, as predicted by the expansion after Corollary~\ref{cor:edge2d}. On the $28^\circ$ mesh the limiting edge faces angles of $67.8^\circ$ and $112.0^\circ$. On the star of this edge the threshold is sharp. The response changes sign between $0.999$ and $1.001$ times the bound.

On the full meshes the two-step paths raise the guaranteed scalar contrast to $1.39$, $1.82$ and $2.52$. The three meshes have $68$, $78$ and $136$ edges that face an obtuse angle, and the path condition improves the bound for each of them. At the path bound, $18$, $20$ and $66$ edges need a path, and only $4$, $0$ and $8$ of these paths have a shared step. Violations were found at contrasts between $2.5$ and $3.7$. On the $33^\circ$ mesh the guaranteed value $2.52$ is close to the violation at $2.81$. Arbitrary contrasts are safe for scalar coefficients on nonobtuse triangulations, which exist for every polygon~\cite{BMR95}.

The orientation of a tensor matters as well. On the star of six equilateral triangles with $\mathbf B=I+(\kappa-1)vv^T$ and a unit vector $v$ perpendicular to the edge $PQ$, the datum $g_h=-\phi_Q$ gives $u_h(P)=-0.0043$, $0$ and $0.0041$ for $\kappa=2.9$, $3$ and $3.1$. If $v$ is parallel to $PQ$, all offdiagonal entries are negative at $\kappa=3.1$.

\paragraph{Drift and reaction} Next we test the criterion with lower-order terms on the nonlinear problem
\begin{equation}\label{eq:test2}
-\mu_0\Delta u+\frac{1}{1+u^2}\,\mathbf e_1\cdot\nabla u+\frac{u}{1+\epsilon|u|}=f\ \ \text{in }\Omega,\qquad u=0\ \text{on }\partial\Omega,
\end{equation}
with $\mu_0=10^{-2}$ and $\epsilon=10^{-3}$. The domain is the rhombus spanned by $\mathbf e_1=(1,0)$ and $(1/2,\sqrt3/2)$, with equilateral triangles of side $h=1/N$. The source is $f=1$ in the band $x_1-x_2/\sqrt3>0.7$ along the outflow edge and $f=0$ elsewhere. Drift and reaction are evaluated at the barycentres. Picard iteration reached changes and relative residuals below $10^{-12}$. The maximum principle requires $u_h\ge0$.

The drift $\mathbf e_1/(1+u^2)$ lies in the unit ball and also on the segment $\{s\mathbf e_1:0\le s\le1\}$. We compare three margins, which certify nonpositive entries when they are positive:
\begin{itemize}[leftmargin=*]
\item $m_G=\frac{\mu_0}2-\frac h3-\frac{h^2}{12}$ from the elementwise Corollary~\ref{cor:h0},
\item $m_B=8\mu_0-\frac8{\sqrt3}h-h^2$ from the edge criterion for the unit drift ball,
\item $m_D=8\mu_0-4h-h^2$ from the edge criterion for drifts $s\mathbf e_1$ with $0\le s\le1$.
\end{itemize}

\begin{table}[!htbp]\centering\small
\caption{Problem \eqref{eq:test2} on equilateral triangles. Bold entries mark the first positive margin. $A_*$ is the largest offdiagonal entry and $n_-$ the number of nodal values below $-10^{-12}$.}\label{numtri}\par\smallskip
\setlength{\tabcolsep}{3.8pt}
\renewcommand{\arraystretch}{1.13}
\begin{tabular*}{\linewidth}{@{\extracolsep{\fill}}rrrrrrrr@{}}
\toprule
\multicolumn{2}{@{}c}{Mesh} & \multicolumn{3}{c}{Margins} & \multicolumn{3}{c@{}}{Computed values}\\
\cmidrule(r){1-2}\cmidrule(lr){3-5}\cmidrule(l){6-8}
$N$ & $h=1/N$ & $10^3m_G$ & $10^3m_B$ & $10^3m_D$ & $A_*$ & $\min u_h$ & $n_-$\\
\midrule
48 & $0.02083$ & $-1.9806$ & $-16.6591$ & $-3.7674$ & $+2.72\times 10^{-4}$ & $-1.70\times 10^{-6}$ & 13\\
50 & $0.02000$ & $-1.7000$ & $-12.7760$ & $-0.4000$ & $+2.89\times 10^{-5}$ & $0$ & 0\\
51 & $0.01961$ & $-1.5680$ & $-10.9492$ & $\boldsymbol{+1.1842}$ & $-8.55\times 10^{-5}$ & $0$ & 0\\
58 & $0.01724$ & $-0.7719$ & $\boldsymbol{+0.0682}$ & $+10.7372$ & $-7.75\times 10^{-4}$ & $0$ & 0\\
67 & $0.01493$ & $\boldsymbol{+0.0063}$ & $+10.8399$ & $+20.0757$ & $-1.45\times 10^{-3}$ & $0$ & 0\\
\bottomrule
\end{tabular*}
\end{table}
Table~\ref{numtri} shows that the more precise the information on the drift, the coarser the mesh that can be certified, namely $N=67$, $58$ and $51$. The last value is optimal for this problem, because the computed entries change sign between $N=50$ and $N=51$. The reason is that the drift is close to its extreme value $\mathbf e_1$ where $u\approx0$. At $N=50$ some entries are positive but the solution has no undershoot. Undershoots occur at $N=48$.

\subsection{Nonlinear diffusion on squares}\label{sec:num-sq}
In this example the diffusion coefficient depends on the solution. On the unit square with $u=0$ on the boundary we solve
\begin{equation}\label{eq:test3}
 -\operatorname{div}\Bigl(\mu_0\Bigl(1+\frac{2u^2}{u^2+u_0^2}\Bigr)\nabla u\Bigr)+\frac{u}{1+\epsilon|u|}=f
\end{equation}
with $\mu_0=\epsilon=10^{-3}$ and $u_0=0.1$. The source is $f=1$ in the disc of radius $1/4$ around the centre and $f=0$ elsewhere, integrated with $8\times8$ Gauss points per cell. The coefficient lies between $\mu_0$ and $3\mu_0$, so the contrast is $\kappa=3$, and the reaction bound is $\beta=1$. We use the $2\times2$ Gauss rule on $N\times N$ grids. Corollary~\ref{gauss2} certifies the DMP if
\[
 m=1-\frac{\sqrt3-1}2(\kappa-1)-\frac{\beta h^2}{3\mu_0}\ge0,
\]
which holds for $N\ge36$. Separate estimates of the two directions would require $m_{\rm sep}=2-\kappa-\beta h^2/(3\mu_0)\ge0$. This is impossible for $\kappa>2$, however fine the mesh is.

\begin{table}[!htbp]\centering\small
\caption{Problem \eqref{eq:test3} with solution-dependent diffusion of contrast $3$ on squares. The bold entry marks the first grid certified by Corollary~\ref{gauss2}. Separate directional estimates certify no grid. $A_*$ and $n_-$ are as in Table~\ref{numtri}.}\label{tab:nonlinear}\par\smallskip
\renewcommand{\arraystretch}{1.12}
\begin{tabular*}{.92\linewidth}{@{\extracolsep{\fill}}rrrrrrr@{}}
\toprule
 & \multicolumn{2}{c}{Margins} & \multicolumn{4}{c@{}}{Computed values}\\
\cmidrule(lr){2-3}\cmidrule(l){4-7}
$N$ & $m_{\rm sep}$ & $m$ & $A_*$ & $\min u_h$ & $\max u_h$ & $n_-$\\
\midrule
10 & $-4.333$ & $-3.065$ & $+8.12\times 10^{-4}$ & $-5.07\times 10^{-3}$ & $0.988$ & 24\\
18 & $-2.029$ & $-0.761$ & $+1.21\times 10^{-5}$ & $0$ & $0.977$ & 0\\
19 & $-1.923$ & $-0.655$ & $-2.34\times 10^{-5}$ & $0$ & $0.973$ & 0\\
35 & $-1.272$ & $-0.004$ & $-2.43\times 10^{-4}$ & $0$ & $0.972$ & 0\\
36 & $-1.257$ & $\boldsymbol{+0.011}$ & $-2.48\times 10^{-4}$ & $0$ & $0.973$ & 0\\
\bottomrule
\end{tabular*}
\end{table}
The solution on the coarsest grid in Table~\ref{tab:nonlinear} has $24$ negative nodal values. The computed entries become nonpositive between $N=18$ and $N=19$, which is earlier than guaranteed. The positive entries occur where $u\approx0$. There the coefficient is almost constant, and only the reaction term matters. The certificate has to cover every coefficient with contrast $3$, and no knowledge of the solution is needed to apply it.

\subsection{Square grids beyond the entry threshold}\label{sec:adversarial}
We first illustrate that positive entries can be harmless. On $N\times N$ grids with $N=3,4,8,16$ we choose the coefficient that maximizes one interior edge entry $a_{PQ}$, at the contrasts guaranteed by Theorem~\ref{thm:fixed}. This gives $a_{PQ}\approx0.029$ for $\kappa=4.69$ with exact integration on $64\times64$ subcells and $a_{PQ}\approx0.038$ for $\kappa=4.04$ with the $2\times2$ Gauss rule. Both matrices in \eqref{eq:dmptest} remain positive on all grids, with smallest entry $1.8\cdot10^{-5}$ at $N=16$.

To see how far the bounds of Theorem~\ref{thm:fixed} are from the true thresholds, we search for violations at contrasts as low as possible. For a free vertex $P$ next to the boundary and a Dirichlet vertex $Q$, we minimize the response at $P$ to the boundary datum $\phi_Q$ over coefficients with values in $[1,\kappa]$. The unknowns are the four Gauss values per square or, for exact integration, constant values on subcells. The search alternates between two steps. For a fixed two-valued pattern it determines the contrast at which the response vanishes. At this contrast it resets each value to $1$ or $\kappa$ according to the sign of the adjoint gradient. For exact integration the pattern is refined from $4\times4$ to $32\times32$ subcells.

\begin{figure}[!htbp]
 \centering
\includegraphics[width=450.16bp]{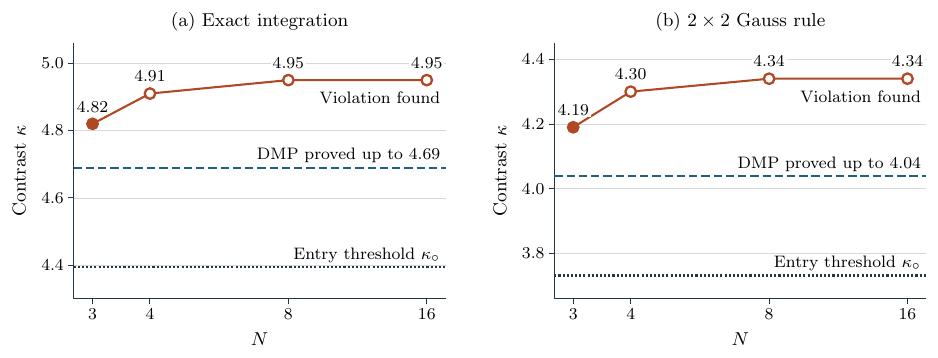}
\caption{Smallest contrasts at which violations were found on $N\times N$ grids, rounded up to two decimals. (a) Exact integration on $32\times32$ subcells per square. (b) $2\times2$ Gauss rule. Filled markers ($N=3$) are certified in exact arithmetic (Proposition~\ref{prop:upper}), and open markers are floating-point results. Below the dashed line the DMP holds on all these grids by Theorem~\ref{thm:fixed}. The dotted line is the entry threshold $\kappa_\circ$. The $N$ axis is logarithmic.}\label{fig:globalgap}
\end{figure}
Figure~\ref{fig:globalgap} shows the results. The lowest contrasts were found for $N=3$. On finer grids the violations occur at slightly larger contrasts, which level off at $4.95$ for exact integration and at $4.34$ for the Gauss rule. The guaranteed bounds $4.69$ and $4.04$ are thus within $3$ to $4$ percent of the certified violations. Since the search may miss better coefficients, it does not provide lower bounds for the true thresholds.

\subsection{The best height of prisms}\label{sec:num-prism}
Theorem~\ref{thm:generalprism} and Corollary~\ref{cor:lattice} predict that the admissible contrast depends strongly on the height of the prisms. We test this on a mesh of $3\times3$ rhombic base cells, each split into two triangles, and three layers, with full Dirichlet boundary. We use the equilateral base and the base with angles $40^\circ,70^\circ,70^\circ$ from Example~\ref{ex:skew}, both with a side of length $h=1$. For each height we search for a violation with the same procedure as in Subsection~\ref{sec:adversarial}. The coefficient is constant on $1728$ subprisms of each prism, and the response is tested for boundary nodes in the same layer as $P$ and on the same vertical line.

\begin{figure}[!htbp]
 \centering
\includegraphics[width=455.65bp]{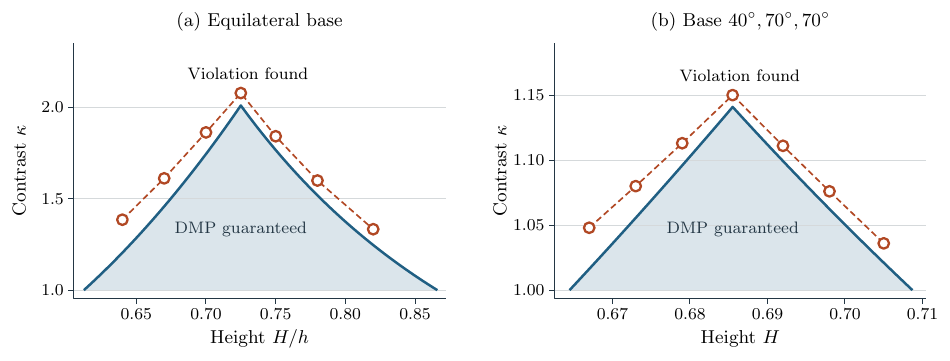}
\caption{Contrast and height of prisms on a mesh with three layers. The solid line is the contrast up to which the DMP is guaranteed, namely $\min\{K_H,K_V\}$ in (a) and $\min\{K_H,K_a\}$ in (b). The markers show the smallest contrasts at which a violation was found (floating-point results). (a) Equilateral base. (b) Base with angles $40^\circ,70^\circ,70^\circ$, for which the local criterion admits no height at all.}\label{fig:prisms}
\end{figure}
Figure~\ref{fig:prisms} confirms the prediction. For both bases the violations found lie slightly above the guaranteed contrast and are highest at the predicted best height. Below this height the violations occur for horizontal pairs and above it for vertical pairs. At the best height of the equilateral base, contrasts up to $2.009$ are safe, and a violation was found at $2.077$. If the height deviates by about eight percent, the guaranteed contrast drops to about $1.5$ and the violations found drop to about $1.6$. For the skew base the local criterion of Theorem~\ref{thm:generalprism} admits no height, not even for constant diffusion. The assembled criterion guarantees contrasts up to $1.140$ at $H\approx0.6855$, and the smallest violation found there is at $1.150$.

\section{Conclusions}\label{sec:conclusion}
The largest value of each stiffness entry over a class of coefficients can be computed exactly. If these values are nonpositive for all offdiagonal entries, the DMP holds for the whole class, and on mesh families containing stars this is also necessary. This gives explicit conditions for simplices, rectangles and prisms. On a fixed larger mesh they need not be necessary, and two-step paths extend the guarantee on many triangular and square meshes. On patches with only two free vertices the path inequality is also necessary, although another pair of nodes can make the DMP fail there at a smaller contrast. The sufficient conditions of Sections~\ref{sec:matrix}--\ref{sec:prism} apply to every solution of a nonlinear discrete problem whose coefficients satisfy the bounds. Those of Section~\ref{sec:beyond} require the stated structure of the frozen coefficient.

\paragraph{How to apply the criteria} Suppose that bounds $\mu_0,\mu_1$ for the diffusion, and $\beta$ and $\omega$ for reaction and drift, are available. Items 2--5 are for scalar diffusion.
\begin{enumerate}[leftmargin=*]
\item On triangles, evaluate \eqref{eq:kappaedge} for each interior edge with a free endpoint. The DMP holds if $\kappa$ does not exceed the smallest value and the angle opposite each Neumann edge with a free endpoint is at most $\pi/2$ (scalar) or $2\arctan(\kappa^{-1/2})$ (tensor). For scalar diffusion only edges facing an obtuse angle matter, and with full Dirichlet boundary the edges that fail may satisfy \eqref{eq:tripath} instead. With drift, reaction or Robin terms, evaluate \eqref{eq:edge2dfull}.
\item On rectangles, check \eqref{rectexact}, or \eqref{rectgauss} for the $2\times2$ Gauss rule. The bounds may be taken separately on each cell, since only the variation within a cell matters.
\item On square meshes with full Dirichlet boundary and pure scalar diffusion, the DMP holds up to $\kappa=4.69$ (exact integration) or $4.04$ ($2\times2$ Gauss rule) if every free vertex has a free horizontal and a free vertical neighbour.
\item On squares, if the coefficient has the Lipschitz constant $L$ on each cell, check $\frac{3Lh}{20}+\frac{\beta h^2}3\le\mu_0$, which does not involve the contrast.
\item On prisms, choose the height at the crossing of the two bounds in Theorem~\ref{thm:generalprism} or Corollary~\ref{cor:lattice}.
\end{enumerate}
Refinement removes the restrictions caused by drift and reaction if the diffusion part satisfies the criterion with a strictly positive margin. The contrast restriction remains if the coefficient can vary strongly inside a rectangle or prism, or between neighbouring simplices.

\paragraph{Open problems} For exact integration, the largest contrast that is safe on all square meshes satisfying \eqref{eq:freeneigh} lies in $[4.69,4.82)$, and its value is open. Among $N\times N$ grids, $N=3$ seems to be the worst case. By Remark~\ref{rem:limit} the inequality for a single path is nearly exhausted. Condensing more than one node could narrow the remaining gap on squares and on the Delaunay meshes in Table~\ref{tab:simplex}. Lemma~\ref{lem:path} covers mixed boundary conditions, tensor diffusion and all element types of Section~\ref{sec:model}, but we have evaluated it only for scalar diffusion on triangles and squares with full Dirichlet boundary. Reaction, rectangles, tensors and tetrahedra are natural next steps. Finally, our arguments use nonnegative basis functions. Higher-order elements need different techniques~\cite{LZ20,CZ24}.

\section*{CRediT authorship contribution statement}
\textbf{G\'abor Maros:} Conceptualization, Methodology, Formal analysis, Software, Validation, Visualization, Writing -- original draft, Writing -- review \& editing.

\section*{Funding}
This research did not receive any specific grant from funding agencies in the public, commercial, or not-for-profit sectors.

\section*{Declaration of competing interests}
Declarations of interest: none.

\section*{Data availability}
The supplement (ancillary files) contains the code and the data for all numerical results, the violating coefficients on square grids and a supplementary note. Exact certificates are given for the introductory example, Theorem~\ref{thm:fixed}(a), the violations in Remark~\ref{rem:limit} and Proposition~\ref{prop:upper}, and the Lipschitz bounds in the note. The other computed values are floating-point results. Its \texttt{README.md} explains how to reproduce them.

\section*{Declaration of generative AI and AI-assisted technologies in the manuscript preparation process}
During the preparation of this work, the author used Claude (Anthropic) to assist with literature research, checking mathematical arguments, with numerical code development and verification, manuscript organization and editing. After using these tools, the author reviewed and edited the content as needed and takes full responsibility for the content of this manuscript.

\appendix
\section{Prism envelopes}\label{app:prism}
\begin{proof}[Proof of Proposition~\ref{prismexact}]
The basis functions are $\phi_{i,k}=\lambda_i\psi_k(t)$ with $t=x_3/H$, $\psi_0=1-t$ and $\psi_1=t$. Up to reflection in the midplane, the gradient products of the horizontal, vertical and cross-layer pairs are
\[
 G_{\rm h}=-\varsigma_{ij}(1-t)^2+Z\lambda_i\lambda_j,\qquad
 G_{\rm v}=D_it(1-t)-Z\lambda_i^2,\qquad
 G_{\rm c}=-\varsigma_{ij}t(1-t)-Z\lambda_i\lambda_j\le0 .
\]
By \eqref{scalar} the diffusion envelope is $\mu_0\int_KG+(\mu_1-\mu_0)\int_K\pos{G}$. The integrals over $K$ equal $H$ times the integrals over $T\times[0,1]$. With $\int_T\lambda_i\lambda_j=|T|/12$ and $\int_T\lambda_i^2=|T|/6$, the constant-coefficient parts and the reaction terms, which add $\beta|T|H/36$, $\beta|T|H/36$ and $\beta|T|H/72$, follow immediately~\cite{HKV09,BKK25}. It remains to integrate the positive parts of $G_{\rm h}$ and $G_{\rm v}$.

\emph{Horizontal pairs.} Since $\lambda_i\lambda_j\le1/4$ and $Z\le4\varsigma_{ij}$, we have $Z\lambda_i\lambda_j\le\varsigma_{ij}$. For fixed $\lambda$, integration in $t$ gives $\frac23(Z\lambda_i\lambda_j)^{3/2}\varsigma_{ij}^{-1/2}$. With $\int_T(\lambda_i\lambda_j)^{3/2}\dd x=2|T|\,\Gamma(5/2)^2/\Gamma(6)=3\pi|T|/320$ we obtain $|T|U_{ij}$.

\emph{Vertical pairs.} We have $t(1-t)=\frac14-(t-\frac12)^2$. For fixed $\lambda_i=u$ the integral of $\pos{G_{\rm v}}$ in $t$ is $\frac{D_i}6\pos{1-u^2/\ell_i^2}^{3/2}$. The set $\{\lambda_i\ge u\}$ is a triangle of area $(1-u)^2|T|$, so $\int_Tf(\lambda_i)\dd x=2|T|\int_0^1(1-u)f(u)\dd u$. With $\ell_i\le1$, $\int_0^1(1-v^2)^{3/2}\dd v=3\pi/16$ and $\int_0^1v(1-v^2)^{3/2}\dd v=1/5$ we obtain $|T|V_i$.

The monotonicity of $U_{ij}$ is clear. The function $\frac{3\pi}{16}\ell-\frac{\ell^2}5$ increases on $(0,1]$, and $\ell_i$ decreases with $Z$, so $V_i$ decreases.
\end{proof}

\section{Integrals over half-planes}\label{app:straight}
\begin{proof}[Proof of \eqref{eq:halfplane}]
We integrate along vertical lines and distinguish how the boundary line of $\Pi$ cuts the square. Put $t=1-y$, $a=x(1-x)\le1/4$ and $E=\Pi\cap[0,1]^2$, so that $G=a-t^2$. If the line is vertical, each vertical fibre lies in $E$ or misses it, and $\int_0^1G\dd t=a-\frac13<0$, so $\int_EG\le0$. Otherwise there is an affine function $\sigma(x)=\sigma_0+m(x-\frac12)$ such that, with $s=\min\{1,\max\{0,\sigma\}\}$, either all fibres of $E$ are $\{t\le s(x)\}$ or all are $\{t\ge s(x)\}$.

In the second case, $\int_s^1(a-t^2)\dd t$ as a function of $s$ decreases on $[0,\sqrt a]$ and increases on $[\sqrt a,1]$. Its values at $s=0$ and $s=1$ are $a-\frac13<0$ and $0$. Hence $\int_EG\le0$.

In the first case we may assume that $s$ is not constantly $0$ or $1$, since these values give $0$ and $-\frac16$. Then
\[
 \int_EG=\int_0^1\Bigl(as-\frac{s^3}3\Bigr)\dd x=\int_0^1 s\,\Bigl(a-\frac16\Bigr)\dd x+\int_0^1 q(s)\dd x,\qquad q(s)=\frac s6-\frac{s^3}3 .
\]
On $[0,1]$ the function $q$ attains its maximum $1/(9\sqrt6)$ only at $s=1/\sqrt6$, and $\int_0^\tau q=(\tau^2-\tau^4)/12$. The primitive $W(x)=\int_0^x(a-\frac16)=-x(x-1)(2x-1)/6$ is odd about $x=\frac12$, negative on $(0,\frac12)$ and positive on $(\frac12,1)$, and $|W|\le1/(36\sqrt3)$.

By symmetry we may assume $m\ge0$. Let $(x_1,x_2)$ be the possibly empty interval on which $0<\sigma<1$. There $s'=m$, and $s'=0$ elsewhere, so integration by parts gives $\int_0^1s(a-\frac16)\dd x=-m\int_{x_1}^{x_2}W\dd x$. The line can cut the square in three ways.

(i) \emph{It crosses both vertical sides.} Then $(x_1,x_2)=(0,1)$ and the first integral vanishes because $W$ is odd about $\frac12$. Thus $\int_EG=\int_0^1q(s)\dd x\le1/(9\sqrt6)$, with equality only for $s\equiv1/\sqrt6$.

(ii) \emph{It reaches the edge $t=1$ of the node pair before $x=1$.} Then $m>0$, $s=1$ on $[x_2,1]$ and $m(x_2-x_1)\le1$, so the first integral is at most $\max|W|=1/(36\sqrt3)$. Substituting $\tau=s(x)$ gives $\int_{x_1}^{x_2}q(s)\dd x=m^{-1}\int_{s(x_1)}^1q\le0$. Since $q(1)<0$ and $q(0)=0$, we get $\int_EG\le1/(36\sqrt3)$.

(iii) \emph{It meets the edge $t=0$ but not the edge $t=1$.} Then $x_2=1$ and $s=0$ on $[0,x_1]$. Since $\int_0^1W=0$ and $W$ is first negative and then positive, $\int_{x_1}^1W\ge0$, and the first integral is nonpositive. With $\tau=s(1)=m(1-x_1)\le1$,
\[
 \int_0^1q(s)\dd x=\frac1m\int_0^\tau q=\frac{(1-x_1)(\tau-\tau^3)}{12}\le\frac1{18\sqrt3}.
\]
Since $1/(36\sqrt3)<1/(18\sqrt3)<1/(9\sqrt6)$, this proves \eqref{eq:halfplane} and shows that equality holds only for $\Pi\cap[0,1]^2=\{y\ge1-1/\sqrt6\}$.
\end{proof}

\section{The contrast 4.6 without a computer}\label{app:hand}
\begin{proof}[Proof of \eqref{eq:kappa2} for $\kappa=4.6$ and exact integration]
We use the notation of the proof of Theorem~\ref{thm:fixed} and show for $\theta=0.058$ that
\[
 a_{ij}+\theta a_{ik}\le0\qquad\text{and}\qquad a_{kj}+\theta a_{kk}\le0\ \text{ if }a_{ij}>0 .
\]
Then $a_{ij}\,a_{kk}\le-\theta a_{kk}\,a_{ik}\le a_{ik}\,a_{kj}$, which is \eqref{eq:kappa2}.

\emph{First inequality.} In polar coordinates $1-x=r\cos\varphi$, $1-y=r\sin\varphi$ and with $s=\cos\varphi+\theta\sin\varphi$ we have $G_{ij}+\theta G_{ik}=r(s-(1+\theta)r)$, which is positive for $0<r<s/(1+\theta)$. This region is a part of a disc with radius $\sqrt{1+\theta^2}/(2(1+\theta))$ and lies in the unit square, since $\sqrt{1+\theta^2}\le1+\theta$. Hence
\[
 \int_{[0,1]^2}\bpos{G_{ij}+\theta G_{ik}}=\int_0^{\pi/2}\frac{s^4}{12(1+\theta)^3}\,\dd\varphi
 =\frac{(1+\theta^2)\bigl(3\pi(1+\theta^2)+16\theta\bigr)}{192(1+\theta)^3}<0.0459 .
\]
By \eqref{eq:condI}, $\mathcal E(\phi_i,\phi_j+\theta\phi_k)\le0$ holds for values of this integral up to $0.0460$.

\emph{Second inequality.} If $a_{ij}>0$, then
\[
 a_{kj}+\theta a_{kk}\le a_{kj}+\theta a_{kk}+4a_{ij}\le\Sigma_\kappa(G_{kj}+\theta G_{kk}+4G_{ij})+2\kappa\theta+4m_+(\kappa-\kappa_\circ),
\]
and the right-hand side is nonpositive if $\int\pos{\theta G_{kk}+4G_{ij}+G_{kj}}\le0.1076$. Put $t=1-y$. Then
\[
 \theta G_{kk}+4G_{ij}+G_{kj}=q(x)-1.116\,t-2.942\,t^2,\qquad q(x)=0.116+2.884\,x-2.942\,x^2 .
\]
Since $0<q<1$ on $[0,1]$, this is positive for $0\le t<t_*(x)$ and negative for $t_*(x)<t\le1$, where $t_*(x)<1$ is its positive zero. With $z=5.884\,x-2.884$ we have $1.116^2+4\cdot2.942\,q(x)=10.928-z^2$, and integration up to $t_*(x)$ gives
\[
 \int_0^1\bpos{q(x)-1.116\,t-2.942\,t^2}\,\dd t=\frac{(10.928-z^2)^{3/2}-1.116^3-6\cdot1.116\cdot2.942\,q(x)}{12\cdot2.942^2}.
\]
Here $\int_0^1q\dd x=433/750$, and $z$ runs from $-2.884$ to $3$. With $R^2=10.928$ the function $(R^2-z^2)^{3/2}$ has the primitive
\[
 \frac z8\,(5R^2-2z^2)\sqrt{R^2-z^2}+\frac{3R^4}8\arcsin\frac zR ,
\]
and the integral over $[0,1]^2$ is less than $0.106$.
\end{proof}

\bibliographystyle{model1b-num-names}
\bibliography{references}
\end{document}